\documentclass[11pt,a4paper,reqno]{amsart}
\usepackage{amsmath,amssymb,amsthm,booktabs,color}
\usepackage[a4paper,inner=30mm,outer=30mm,top=31mm,bottom=27mm,headheight=14pt,headsep=9mm]{geometry}
\usepackage{microtype}
\usepackage[bookmarksnumbered=true,colorlinks=true,linkcolor=blue,citecolor=blue,urlcolor=blue]{hyperref}
\definecolor{paperlink}{rgb}{0.05,0.23,0.41}
\hypersetup{linkcolor=paperlink,citecolor=paperlink,urlcolor=paperlink}
\numberwithin{equation}{section}
\newtheorem{theorem}{Theorem}[section]
\newtheorem{proposition}[theorem]{Proposition}
\newtheorem{lemma}[theorem]{Lemma}

\theoremstyle{definition}

\theoremstyle{remark}

\date{}
\author{Zidong Gao}
\address{School of Mathematics, Northwest University, Xi'an 710127, Shaanxi, P. R. China}
\email{zidonggao@yeah.net}
\author{Miaomiao Ren}
\address{School of Mathematics, Northwest University, Xi'an 710127, Shaanxi, P. R. China}
\email{miaomiaoren@yeah.net}
\makeatletter
\@ifundefined{subjclassname@2020}{%
  \@namedef{subjclassname@2020}{2020 Mathematics Subject Classification}}{}
\makeatother
\title[Explicit limit varieties of groups at odd primes]
{Explicit limit varieties of groups of exponent $p^2$}
\hypersetup{pdftitle={Explicit limit varieties of groups of exponent p squared for every odd prime p}}
\begin{document}
\begin{abstract}
For every odd prime $p$, we exhibit an explicit group $G_p$ of exponent $p^2$
whose variety forms a proper limit subvariety of the metanilpotent variety
introduced by Gupta and Krasilnikov. The group $G_p$ is a restricted direct
product of finite $p$-groups. The variety generated by $G_p$ is locally finite
and nonfinitely based, while all of its proper subvarieties are finitely based.
\end{abstract}
\maketitle
\section{The generating group and the main theorem}\label{intro:section}

A variety of groups is \emph{finitely based} if it can be defined by
finitely many group identities. It is a \emph{limit variety} if it has
no finite basis and every proper subvariety has one. Newman
\cite{Newman} proved that for every prime $p$ there exists a
non-finitely based variety of $p$-groups. For each odd prime $p$,
Gupta and Krasilnikov \cite{GK96} constructed such a variety of
metanilpotent groups of exponent $p^2$. We denote it by
$\mathcal H_p$ and use its defining identities as given in
\cite[Theorem~6]{GK03}.

Every non-finitely based variety contains a limit subvariety.
Indeed, let $\mathcal C$ be a nonempty descending chain of
non-finitely based subvarieties. In the free group of countable rank,
the law subgroups of its members form a chain under inclusion.
Their union is a fully invariant normal subgroup and hence is the
law subgroup of $\bigcap\mathcal C$. If the intersection had a finite
basis, all the words in that basis would belong to the law subgroup
of a single member of $\mathcal C$. That member would then equal the
intersection, contrary to the choice of $\mathcal C$. The assertion
follows by Zorn's lemma.

We give an explicit generating group for a limit subvariety of
$\mathcal H_p$. For each odd prime $p$ we construct finite groups
$O_{p,n}$, indexed by the positive odd integers $n$, and take their
restricted direct product $G_p$. Theorem~\ref{main:bp} identifies
the variety generated by $G_p$. An explicit construction at the
prime two was given by Gao and Zhou \cite{GZ}. For related results
on bigroups and on groups of exponent eight, see Gupta and
Krasilnikov \cite{GK} and Krasilnikov \cite{K03}, respectively.

Throughout the paper $p$ is an odd prime and vector spaces are over
$\mathbb F_p$ unless otherwise specified. We use left-normed
commutators, with $[x,y]=x^{-1}y^{-1}xy$ and $x^y=y^{-1}xy$.
By a law we mean an ordinary group identity $w=1$. Its consequences,
or those of any set of laws, are given by the normal closure of all
substitution instances in the free group of countable rank. Indeed,
every assignment in the quotient by this normal closure lifts to
a substitution in the free group, so the quotient satisfies the
given laws. We follow Neumann \cite{HNeumann} for terminology on
group varieties.

Write $\mathfrak B_p$ for the variety of groups of exponent dividing
$p$, and $\mathcal T_p$ for its subvariety of groups of nilpotency
class at most two. A group belongs to the product variety
$\mathfrak B_p\mathcal T_p$ if it has a normal subgroup in
$\mathfrak B_p$ with quotient in $\mathcal T_p$.

For a variety $\mathcal V$, write $\operatorname{Id}_r(\mathcal V)$ for
the subgroup of the free group on $r$ generators consisting of all
words $w$ such that $w=1$ holds in $\mathcal V$. The quotient by this
subgroup is the relatively free group $F_r(\mathcal V)$.

\subsection{The acting group}
For $V=\mathbb F_p^n$ put $S(V)=V\oplus\Lambda^2 V$ with multiplication
\[
 (a,c)(b,d)=(a+b,c+d+\tfrac12 a\wedge b).
\]
Bilinearity of the exterior product gives associativity. Direct
calculation gives $(a,c)^m=(ma,mc)$ and
$[(a,c),(b,d)]=(0,a\wedge b)$. In particular the elements
$(e_i,0)$ generate $S(V)$, which has order $p^{n+\binom n2}$.
In a group in $\mathcal T_p$, every word in $n$ generators can be
collected into generator powers and powers of the $\binom n2$ basic
commutators, with all exponents reduced modulo $p$. The relatively
free group of rank $n$ therefore has order at most $p^{n+\binom n2}$.
Its natural map onto $S(V)$ is an isomorphism.

We call an element $(a,c)$ of the acting group an \emph{actor}
and its image $a$ in the abelianization its \emph{profile}.
A homomorphism $S(U)\to S(V)$ has the form
\[
 (a,c)\longmapsto\big(fa,(\Lambda^2 f)c+\kappa(a)\big)
\]
with linear $f:U\to V$ and $\kappa:U\to\Lambda^2 V$.
Indeed this formula respects multiplication and gives arbitrary images of
the free generators.

For $c=\sum_{i<j}c_{ij}e_i\wedge e_j$ use the even exterior unit
\[
 X(c)=\prod_{i<j}(1+c_{ij}e_i\wedge e_j).
\]

\subsection{The base group and its quotient}
Take $n$ positive and odd. Let $P=\{1,\ldots,p\}$. For each
$i\in P$ take a copy $M_i$ of $\mathbb F_p[S(V)]$ with basis $b_{i,g}$
indexed by $g\in S(V)$. Call $i$ the colour of $b_{i,g}$.
In the nonunital tensor algebra on $\bigoplus_i M_i$ set every
word containing a repeated colour equal to zero. The resulting
algebra $T^*$ has no terms of length greater than $p$. Put
\[
 B^*=\langle 1+b_{i,g}: i\in P,\ g\in S(V)\rangle\le 1+T^*.
\]
Right multiplication on the index $g$ gives the action of $S(V)$
on $B^*$, with $b_{i,g}^{\,h}=b_{i,gh}$.

For $\varnothing\ne I\subseteq P$ let $L_I$ be the span of
the Lie brackets of basis elements using each colour in $I$
once and no other colour. Here the Lie bracket is $uv-vu$.
A bracket on $I$ can be extended to length $p$ by adjoining
one entry of each missing colour. We call such an extension
a \emph{completion}. On the component of length $p$ define
the linear functional
\begin{equation}\label{cl:phi}
 \Phi(b_{i_1,g_1}\cdots b_{i_p,g_p})
 =\mathbf 1_{\sum a_j=0}
      \operatorname{top}_n\!\left(a_1\wedge X\!\left(\sum_j c_j\right)\right),
 \qquad g_j=(a_j,c_j).
\end{equation}
Here the colours are distinct and $\operatorname{top}_n$ takes the
coefficient of $e_1\wedge\cdots\wedge e_n$.

Put $N_P=\ker(\Phi|_{L_P})$. For a nonempty proper subset
$I\subset P$, define $N_I$ by requiring all completions to vanish
under $\Phi$. Thus $u\in L_I$ belongs to $N_I$ if and only if
\[
 \Phi([u,b_{j_1,g_1},\ldots,b_{j_s,g_s}])=0
\]
for every ordering $(j_1,\ldots,j_s)$ of $P\setminus I$
and every choice of $g_1,\ldots,g_s\in S(V)$. Thus each
$N_I$ is given by finitely many linear equations over $\mathbb F_p$.
Set
\[
 N=\langle 1+u:u\in N_I,\ \varnothing\ne I\subseteq P\rangle,
 \qquad O_{p,n}=(B^*/N)\rtimes S(V).
\]
We verify in Section~\ref{cl:section} that $N$ is a normal
subgroup of $B^*$ preserved by $S(V)$.

\begin{theorem}\label{main:bp}
For every odd prime $p$ the group
\[
 G_p=\bigoplus_{n\ge1,\ n\ {\rm odd}} O_{p,n}
\]
has exponent exactly $p^2$. The variety
$\mathcal B_p=\operatorname{var}(G_p)$ is a locally finite
limit variety contained in $\mathfrak B_p\mathcal T_p$ and is a
proper subvariety of the Gupta--Krasilnikov variety $\mathcal H_p$.
\end{theorem}

\begin{proof}
Each $O_{p,n}$ embeds in $G_p$, and $G_p$ embeds in their direct
product. Thus $G_p$ generates the same variety as the groups $O_{p,n}$.
By Theorem~\ref{cl:main}, each of them has exponent $p^2$, so $G_p$
has exponent $p^2$ as well. The restricted direct product of their
base groups is a normal subgroup of exponent $p$ in $G_p$, and the
quotient belongs to $\mathcal T_p$. Hence
$\mathcal B_p\subseteq\mathfrak B_p\mathcal T_p$.

To prove local finiteness, fix $r\ge1$ and choose an odd
$n\ge r+p-3$. By Theorem~\ref{cl:main}, a word on $r$ generators
is a law of $\mathcal B_p$ exactly when it vanishes on every
$r$-tuple of $O_{p,n}$. Evaluation on these tuples therefore embeds
$F_r(\mathcal B_p)$ in a finite direct power of $O_{p,n}$.

Suppose that $\Sigma$ is a finite basis for $\mathcal B_p$, and
choose $r$ so that each member of $\Sigma$ uses at most $r$ variables.
Take $m\ge2p$ with $2m>r$. By Proposition~\ref{pair:coefficient},
$W_m=1$ is a law of $\mathcal B_p$. By Theorem~\ref{pair:value}, it
does not follow even from all the laws of $\mathcal B_p$ in fewer
than $2m$ variables. In particular it does not follow from $\Sigma$,
a contradiction. Theorem~\ref{cl:main} gives a finite basis for every proper
subvariety of $\mathcal B_p$. Finally,
Proposition~\ref{prop:gk} gives $\mathcal B_p\subsetneq\mathcal H_p$.
\end{proof}

The finite-basis assertion for proper subvarieties uses
Sections~\ref{gp:section}--\ref{cl:section}. An additional law in
$\mathcal B_p$ imposes a bound on iterated commutation in the first
entry of a length-$p$ bracket. This bound allows us to apply the
finite-basis criterion of Section~\ref{pg:section}. For the opposite
assertion about $\mathcal B_p$ itself, Sections~\ref{la:section}
and~\ref{sl:section} associate an exterior coefficient to each law.
In Section~\ref{sec:pairwords} we compute its component of degree
$2m$ for $W_m$. This component vanishes for every consequence of laws
in fewer than $2m$ variables.

\section{A finite-basis criterion below the characteristic}
\label{gp:section}

A variety is called \emph{Specht} if all its subvarieties,
including the variety itself, have finite bases. We give a sufficient
condition for this property in terms of the subgroup
$K_p(G)=G^p\gamma_3(G)$. Here $G^p$ is the subgroup generated by
the $p$th powers and $\gamma_i(G)$ is the $i$th term of the lower
central series. To obtain a single bound for laws in all finite
ranks, we shall use substitutions between relatively free groups
of different ranks.

The quotient $G/K_p(G)$ is the largest quotient of $G$
in $\mathcal T_p$. The values of $u=a^p[b,c,d]$ generate
$K_p(G)$, since its values include all $p$th powers and all
triple commutators. For rank $r$ put $V_r=\mathbb F_p^r$,
$E_r=\Lambda^2 V_r$ and $S_r=F_r(\mathcal T_p)$.
By Section~\ref{intro:section}, $S_r=S(V_r)$ in our coordinates
and $S_r'$ is the central subgroup $0\oplus E_r$.

Write $A_r=\mathbb F_p[S_r]$ and $P_r=\mathbb F_p[E_r]$. We shall
use the ideal $J_r$ of $P_r$ obtained by passing to the even
exterior algebra $B_r=\Lambda^{\rm even}V_r$. More precisely,
$J_r$ is the kernel of the algebra map
\[
 P_r\longrightarrow B_r,\qquad
 [z]\longmapsto X(z)=\prod_{a<b}(1+z_{ab}\,e_a\wedge e_b).
\]
The definition gives $X(c+d)=X(c)X(d)$ and $X(a\wedge b)=1+a\wedge b$.
For the second formula, over the rationals the product is the ordinary
exterior exponential and $(a\wedge b)^2=0$. The product formula after
substituting the coordinates of $a\wedge b$ has integral polynomial
coefficients, so the identity reduces modulo $p$. These two formulas
give naturality under linear maps. Products of the differences
$X(e_i\wedge e_j)-1$ span the even exterior algebra, and expanding
them shows that the units $X(c)$ span it as a vector space.

\begin{theorem}\label{gp:specht}
Let $1\le c<p$ and $s\ge1$. For a group variety $\mathcal W$ put
$F_r=F_r(\mathcal W)$ and $K_r=K_p(F_r)$. Suppose for every finite
$r$ that $K_r$ has class at most $c$, and that $K_r/K_r'$ has exponent
dividing $p$ and is annihilated by $J_r^s$. The right $A_r$-action
here is conjugation through the natural map $S_r\to F_r/K_r$.
Then $\mathcal W$ and all its subvarieties have finite absolute
bases of ordinary group identities.
\end{theorem}

We first embed $\mathcal W$ in a finitely based variety
$\mathcal U$ with the same bounds on $K_r$. It then suffices
to prove that ascending chains of fully invariant normal
subgroups stabilize in the relatively free group of
$\mathcal U$ of countable rank. Indeed, applying this to the
successive closures of a list of additional laws leaves
only finitely many laws to adjoin to a basis of $\mathcal U$.

\subsection{A finite envelope}

Use variables $T_{ab}=[e_a\wedge e_b]-1$ for $a<b$. They present
$P_r$ as a truncated polynomial algebra with $T_{ab}^p=0$.
The kernel $J_r$ is generated by the products of two edges sharing
an endpoint and the signed differences between two matchings on
four distinct endpoints. In the latter case choose the sign that
identifies the two exterior products. Indeed monomials with repeated
endpoints vanish modulo these relations. On any remaining set of
endpoints, switches of two edges reduce a matching to the consecutive
one up to sign. The resulting exterior monomials are independent.
Thus $P_r/J_r=B_r$ and $J_r$ is homogeneous both in polynomial
degree and in the multiplicities of individual endpoints.
Specializations of $J_4$ generate it as an ideal in every rank.

For $P=\sum n_z[z]\in P_4$, let $t^P$ denote a fixed ordered
product of conjugates $t^{\tilde z}$ to integer powers representing
$n_z$. Lift $z$ by a product of basic commutators in four actor
variables. Consider the finite list of words
\[
 u^p,\qquad (\cdots((u^{P_1})^{P_2})\cdots)^{P_s},
\]
where the $P_i$ range independently over a vector-space basis of
$J_4$ and have disjoint actor tuples, also disjoint from $u$.
Each word belongs to $K_r'$ in the relatively free group of
$\mathcal W$ on its variables. Choose for it an equal word there
from $K_p(L_r)'$, where $L_r$ is the absolutely free group on
those variables. This is possible because the quotient map takes
$K_p(L_r)'$ onto $K_r'$. Impose the resulting finitely many equations
and the identity $[u_1,\ldots,u_{c+1}]=1$ on independent copies.

We spell out the commutator argument used here and later.
If a conjugation-invariant set $X$ generates a subgroup $K$,
then $\gamma_iK$ is generated by the simple brackets of length
$i$ on $X$. For the induction step these brackets themselves form
a conjugation-invariant set. Modulo the subgroup generated by
their brackets with $X$, they commute with every member of $X$,
hence with $K$. This gives one inclusion and the reverse follows
from the definition of $\gamma_{i+1}K$. In particular a law on
independent values of $u$ can force $\gamma_i K$ to be trivial,
or central in the whole group, by testing those generators.

The resulting finitely based variety $\mathcal U$ contains both
$\mathcal W$ and $\mathcal T_p$. For the rest of the proof take
$F_r=F_r(\mathcal U)$ and $K_r=K_p(F_r)$. Now $F_r/K_r=S_r$.
The class identity gives class at most $c$ on $K_r$ by the preceding argument. The other equations impose the required two annihilations
on $K_r/K_r'$. Indeed the specializations of the nested operators
annihilate each generating value there, and the central coefficients
commute with arbitrary $A_r$-multipliers. All lower central factors
of $K_r$ are elementary abelian by multilinearity of the graded
commutator. We prove the ascending chain condition for fully invariant
normal subgroups of $F_\omega(\mathcal U)$.

\subsection{Invariant multipliers on a lower central factor}

For $1\le j\le c$ use the relators, in descending order of type,
\[
 x_a^p,\qquad [x_a,x_b]^p,\qquad [[x_a,x_b],x_t]
 \qquad(a\ne b\ \text{in the last two types}).
\]
They normally generate $K_r$ by the class-two presentation. The
ordered tuples of $j$ relators index a direct sum of copies of
\[
                   (A_r/J_r^s A_r)^{\otimes j}
\]
mapping onto $\gamma_j K_r/\gamma_{j+1}K_r$. The map on elementary
shifts takes the left-normed bracket of the shifted relators, or
just the shifted relator for $j=1$. It is well defined by
multilinearity in the first factor $K_r/K_r'$.

For an ascending chain of fully invariant normal subgroups, intersect
each term with $\gamma_j K_r$, project to the factor, and take the
inverse image in this direct sum. The resulting chains are stable
under increasing reindexing of axes and under compatible lifts of
ordinary substitutions. They are also stable under multiplication by
all of $(P_r^{\otimes j})^{\mathfrak S_j}$. To prove this, write
$\beta=\sum_z m_z([z]-1)$ in the augmentation ideal of $P_r$.
Make the simultaneous substitution
\[
                    x_i\longmapsto x_i\prod_z[x_i,\tilde z]^{m_z}.
\]
It fixes actors. Modulo $K_r'$ the change of any word by inserting
factors from $K_r$ at the generators is additive in the inserted
rows, by moving them to the right. For a single $z$ of coefficient
one the substitution is conjugation by $\tilde z$. Thus on first
rows the substitution acts by $1+\beta$, and on the cover it lifts
to multiplication by $(1+\beta)^{\otimes j}$. Choose a basis
$b_1,\ldots,b_t$ of the augmentation ideal. The coefficients of
$(1+\sum_i Z_i b_i)^{\otimes j}$ are the orbit sums on the tensor
basis from $1,b_1,\ldots,b_t$. Since $j<p$, interpolation on $\mathbb F_p^t$
expresses each coefficient as a linear combination of values. This
gives every invariant multiplier.

\begin{lemma}\label{gp:marks}
Let $D=B^{\otimes j}$ for a commutative $\mathbb F_p$-algebra $B$ generated
by a set $\mathcal B$, and let $C=D^{\mathfrak S_j}$. For $j<p$,
$D$ is generated as a $C$-module by products using at most $j-1$
members of $\mathcal B$ in each position.
\end{lemma}

\begin{proof}
For $b=\sum_{i=1}^j Z_i b_i$ with arbitrary $b_i\in\mathcal B$,
write $b^{(t)}$ for its copy in position $t$. The monic polynomial
$\prod_{t=1}^j (Y-b^{(t)})$ has coefficients in
$C[Z_1,\ldots,Z_j]$. Substitute $Y=b^{(l)}$ and equate coefficients
of $Z_1\cdots Z_j$. The leading contribution is
$j!\prod_i b_i^{(l)}$. All remaining contributions are invariant
coefficients times products of fewer than $j$ members in position
$l$. Divide by $j!$ and repeat, reducing the number of factors
outside invariant coefficients. This works with repeated $b_i$.
\end{proof}

\subsection{Filtrations and substitutions}

Filter the cover first by total $J_r$-adic order. The order-$b$
quotient has tensor summands of orders $b_t<s$, $\sum_t b_t=b$.
Keep them together. Each $A_r$ is free over $P_r$ on representatives
of the abelian profiles in $V_r$. At fixed order take the decreasing
filtration by total $T$-degree and then the sum of \emph{all}
associated degrees. Apply these filtrations to subspaces by
intersection and projection. The first filtration is uniformly
finite and the second is finite in each rank.

The following are the induced operations. Multiplication in the
order quotient factors through $B_r$ in each central position. Thus
the doubly graded chains are stable under
$C_r=(B_r^{\otimes j})^{\mathfrak S_j}$. Indeed homogeneous
invariants lift to homogeneous invariants in $P_r^{\otimes j}$ by
averaging, and the action shifts total degree accordingly.
An actor substitution preserves the order filtration by naturality
of $J_r$. Its degree-preserving part on central coefficients uses the
induced linear map on bivectors, by reduction modulo degree two on
each $T_{ab}$. This holds on the order quotients by homogeneity of
$J_r$. On abelian profiles, products of representatives introduce
central units of constant term one, so only the indicated abelian
product remains in degree zero.

We describe the substitution $x_t\mapsto x_l x_t$ for $l<t$ fresh
in the entire source, after embedding in a higher rank. On a single
relator label expand its image modulo $K_r'$ on shifted relators,
and on its coefficients apply the actor substitution. These lifts
preserve both filtrations. They may be chosen so that in degree zero
the unchanged label has coefficient one. All other labels have lower
type or transfer an index from $t$ to $l$, giving priority to the
inner pair over the terminal index of a triple. Here are details.
Modulo the normal closure of the generator triples, class-two
collection of a changed power gives the original power, the power
at $l$ and a multiple of a pair power, since $p\mid\binom p2$.
A changed pair power gives the original one and a pair power with
the transferred index. The residual terms are of triple type.
For a triple expand a changed inner pair by
\[
 [x_l x_t,y]=[x_l,y]^{x_t}[x_t,y],\qquad
 [y,x_l x_t]=[y,x_t][y,x_l]^{x_t}.
\]
Replace each conjugated new pair $d^{x_t}$ by $d[d,x_t]$.
The extra triple has the transferred primary endpoint, and bracketing
it with a generator only takes a group-ring multiple on first rows.
On bracketing the product of pairs, any conjugating pair has central
actor, so its coefficient has degree-zero part one. For a changed
terminal index use $[d,x_l x_t]=[d,x_t][d,x_l]^{x_t}$ first. This
also covers a simultaneous change in the inner pair. To see the
triangularity in this case, write $d_0$ for the old inner pair,
$d$ for the pair with the endpoint moved to $l$, and $q=[d,x_t]$.
The new inner pair is $d q d_0$ or $d_0 d q$. For
$z=x_t,x_l$, expand its bracket with $z$ by
$[ab,z]=[a,z]^b[b,z]$. Modulo $K_r'$ the term $[q,z]$
is $q(z-1)$ in additive row notation. It already has a moved
primary endpoint, as does $[d,z]$. The coefficient of
$[d_0,z]$ is either $1$ or the actor of $dq$, whose profile
is zero. Thus for $z=x_t$ the unchanged triple has coefficient
one on the grade. For $z=x_l$ its terminal endpoint has moved,
regardless of the extra conjugation by $x_t$. Use only the indices involved in each expansion. When inserting
several coordinates, insert them one at a time, identifying the
current ordered set of coordinates with a smaller rank so that
the next inserted index is fresh throughout the source.

Cover the doubly graded sum by a free $C_r$-module. A basis label
records the ordered relators and abelian profiles, and in each
position $t$ a list of $b_t$ quadratic generators of $J_r$ and at
most $j-1$ elementary exterior bivectors. For the quadratic
generators use the types described above, homogeneous in
endpoint multiplicities, with a fixed ordering. The map
multiplies the listed factors in the corresponding component. It is onto by generation of $J_r$ and
Lemma~\ref{gp:marks}. Apart from the profiles, the labels involve
a uniformly bounded number of index occurrences. Reindexings and
the substitution using a fresh index lift semilinearly over $C_r$.

Indeed, linear substitution on elementary bivectors expands
each quadratic into its unchanged part and parts transferring at
least one endpoint. Each such part lies in $J_r$ by naturality of
the exterior presentation and endpoint homogeneity, and expands
on quadratics with exactly those endpoints. The bounded lists of
exterior bivectors expand by linear substitution without increasing
their lengths. The relator and profile lifts were described above.

Take inverse images of the chains in this free module, and extend
them by their spans in the free module on the same labels over
$D_r=B_r^{\otimes j}$. The original submodule is recovered by
intersection, since coordinatewise averaging over $\mathfrak S_j$
retracts $D_r$ onto $C_r$ linearly over $C_r$. The substitution lifts
extend semilinearly to $D_r$, so the extended chains are stable under
them. We can now multiply by exterior monomials independently in
the $j$ positions.

\subsection{Stabilization in all ranks}

We now prove stabilization simultaneously in all ranks. To apply
Higman's lemma \cite{Higman}, we order the basis terms so that an
embedding of their index sequences can be realized by a group
substitution on leading terms.

A basis term over $\mathbb F_p$ consists of the bounded labels,
a word of profiles in $\mathbb F_p^j$, and an even exterior subset
in each of the $j$ positions.
In fixed rank compare terms first by the ordered tuple
of relator types, then by the total primary index multiplicities
in colexicographic order, then similarly by terminal multiplicities,
and finally by the ordered relator indices. The index of a power
and the two inner indices of a pair or triple are primary. Next
compare the combined multiplicities of additional bounded labels
and exterior subsets colexicographically, breaking ties by the
complete bounded label and then the exterior bit lists. Last compare
the word of profile letters colexicographically in a fixed total
order of $\mathbb F_p^j$. Use fixed orders of the finite types and increasing
index comparisons in all tie breaks. Colexicographic comparison
uses the last difference. Increasing reindexings preserve comparisons.

Under a substitution using a fresh index all corrections involving a transfer
decrease this order. The unchanged term copies the profile letter at
$t$ to $l$, preserving comparisons because $l<t$. Its coefficient
is one. Multiplication by a fixed exterior monomial in each position
preserves leading terms whenever the leading product survives.
Every surviving term gains the same multiplicities and the same
bits, up to a unit sign.

Encode each term as a word in index order, retaining unused indices,
with profile letters, exterior bits and all named bounded index
occurrences at each place. Mark also the last occurrence of each
nonzero profile letter. Partition by bounded label types and the
set of nonzero profile letters present. There are finitely many
parts and a finite alphabet within each. By Higman's lemma \cite{Higman} the
equal-letter subsequence order in each part is a well-quasi-order.
Indeed, for all words on the finite alphabet, suppose there is
an infinite sequence with no forward embedding. At each place
choose a shortest word allowing such a continuation. No word is
empty. Infinitely many terms have the same last letter. Keep the
prefix preceding the first of these, and follow it by these terms
alone with their last letters deleted. Any forward embedding would
yield one in the original sequence, contradicting the minimal
choice of the first shortened term.

Given an embedding, reindex the entire source rank accordingly.
All bounded occurrences are already matched. In each exterior position the unmatched bits
equal to one are even in number, since the matched subset
and the target subset both have even size. Each additional
nonzero profile letter can be copied from its matched last occurrence
to the fresh earlier index. The chosen lifts keep other new indices
fresh. Multiply finally by the missing exterior subsets, each of
even size. Thus any vector with a given leading term can be taken
to a vector with the prescribed larger leading term.

Write $H_{a,r}$ for the extended subspace at stage $a$ and rank
$r$. Suppose there are infinitely many stages $a$ at which
$H_{a,r}\subsetneq H_{a+1,r}$ for at least one rank $r$.
At each such stage choose one such rank $r_a$, and in
$H_{a+1,r_a}\setminus H_{a,r_a}$ choose a vector $v_a$ with
least possible leading term. The choice of a minimum is within
a single finite rank. By the well-quasi-order there are stages
$a<b$ such that the leading term of $v_a$ embeds in that of
$v_b$. Apply the operations just constructed to $v_a$.
The result belongs to $H_{a+1,r_b}\subseteq H_{b,r_b}$ and
has the leading term of $v_b$. Subtract a scalar multiple
from $v_b$ to cancel this term. The difference is still
outside $H_{b,r_b}$, contradicting minimality. Consequently there is a single stage after which the chain is
constant in every rank.

To deduce stabilization of the original chain, consider two nested
subspaces $A\subseteq B$ of a filtered space. If their induced graded subspaces agree, then for $v\in B$ of filtration order $i$
one can subtract an element of $A$ leaving a vector of order
at least $i+1$. Iteration gives $v\in A$ if the filtration
terminates. Apply this after all strict steps, comparing
with the union, separately at each rank. Pullback along a
surjective cover detects equality, and the averaging retraction
detects equality before extension of scalars.

Descending through the free covers and both filtrations gives
simultaneous stabilization in every rank. The second filtration
requires only rankwise finiteness because one stage worked for the
entire graded sum. There are finitely many orders and lower central
factors. On the actor quotient the chain stabilizes also. Indeed
a nontrivial fully invariant relation in $S_\omega$ either has a
nonzero generator exponent and forces triviality by deletion, or
has a nonzero commutator coefficient and forces commutativity by
retaining two variables. Endomorphisms of the free actor quotient
lift by freeness. Rank inclusions retract, and the groups and factors
in countable rank are the unions of their finite-rank versions.
Equality of the images of nested subgroups on these successive
factors implies equality by successive correction of representatives.
The chain condition now gives Theorem~\ref{gp:specht} by the
finite-envelope argument above.

\section{The auxiliary variety and its identities}
\label{pg:section}

We first consider an auxiliary family of groups in even dimension.
The acting group $S(V)$ and the relation that kills words with a
repeated colour are the same as in Section~\ref{intro:section}.
The difference lies in the functional on words of length $p$. Here the
weight is determined by the first colour, and the central coordinate
contributes its top exterior coefficient.

Let $V=\mathbb F_p^n$ with $n$ positive and even. Write
$G_{p,n}$ for the split extension defined in \eqref{pg:group}
and put
\[
 \mathcal A_p=\operatorname{var}\{G_{p,n}:n\ge2\text{ even}\}.
\]

\begin{theorem}\label{pg:main}
The groups $G_{p,n}$ defined below have exponent $p^2$ and order
\[
 p^{\,n+\binom n2+(3\cdot 2^{p-2}+p-3)p^n 2^{n-1}+1}.
\]
Each is a split extension of a metabelian base of class $p$ and exponent
$p$ by the free class-two exponent-$p$ group on $n$ generators.
For $r\ge1$ and every even $n\ge r+p-3$,
\[
 \operatorname{Id}_r(\mathcal A_p)=\operatorname{Id}_r(G_{p,n}).
\]
The variety is locally finite and its identity problem is decidable.
Every proper subvariety satisfies an additional polarized
identity of length $p$, of the form specified in
\eqref{pg:polarized}. Such identities in $\mathcal A_p$ are decided by
the finite exterior tests \eqref{pg:moments}.
\end{theorem}

The last assertion reduces the analysis of proper subvarieties
to brackets with independent inputs. The resulting finite-basis
criterion is Theorem~\ref{pg:cutoff}.

For even
$n$, let $\operatorname{top}$ take the coefficient of the ordered
volume monomial in $\Lambda V$. The pairing by multiplication followed
by $\operatorname{top}$ is nondegenerate on $\Lambda^{\rm even}V$,
by taking complementary basis monomials.

\subsection{A graded algebra and a group of units}

Use the set $P=\{1,\ldots,p\}$ of \emph{colours}. For each $i\in P$
take a regular row space $M_i=\mathbb F_p[S(V)]$ with basis $b_{i,g}$.
Set $\lambda_1=1,\ \lambda_2=-1$, and $\lambda_i=0$ for $i>2$.
Start with the nonunital tensor algebra on $\bigoplus_i M_i$.
Discard every tensor word with a repeated colour. This is a two-sided
ideal and the remaining words have length at most $p$. On length
$p$ use the functional
\begin{equation}\label{pg:phi}
 \Phi_\lambda(b_{i_1,g_1}\cdots b_{i_p,g_p})
 =\lambda_{i_1}\,{\bf1}_{\sum_j a_j=0}\,
                 \operatorname{top} X\!\left(\sum_j c_j\right),
 \qquad g_j=(a_j,c_j).
\end{equation}
The colours here are all distinct. Factor by the kernel of $\Phi_\lambda$ in
length $p$, which is an ideal since all products increasing length
further are zero. Call the algebra $T$, graded by the subsets of $P$
that occur. On the indicated support, simultaneous right translation
of the $g_j$ by $(b,d)$ changes the central sum by
$p d+\tfrac12(\sum a_j)\wedge b=0$, and keeps the profile sum fixed.
So the actors act on $T$ by right translation of all indices and fix
its scalar top component.

The group of units $1+T$ has exponent dividing $p$. Indeed
$(1+x)^p=1+x^p$, and only degree-one entries of $x$ can contribute
to $x^p$. For fixed choices of one basis entry per colour, their
coefficient sum under $\Phi_\lambda$ is proportional to
$(p-1)!\sum_i\lambda_i=0$.
On the other hand, the left-normed Lie bracket of $p$ distinct-colour
basis entries, with Lie bracket $uv-vu$, maps to
\begin{equation}\label{pg:lie}
 (\lambda_{i_1}-\lambda_{i_2})\,{\bf1}_{\sum a_j=0}\,
               \operatorname{top} X\!\left(\sum c_j\right).
\end{equation}
In a Lie bracket of length at least two the sum of all associative
word coefficients is zero. Hence bracketing with the next letter on
the right adds no contribution from the terms beginning with that
new letter. The first two entries give the stated difference. The
profile and central factors are common to all permutations. In
particular the degree-$p$ Lie space has dimension one, by using
colours $1,2$ first and choosing the central sum to have nonzero top
coefficient.

Let $L_I$ be the subspace of the Lie algebra generated by the
$M_i$ in the component with colour set $I\ne\varnothing$.
It is spanned by left-normed brackets, by skew symmetry and Jacobi.
The subgroup $B^*$ of $1+T$ generated by the $1+b_{i,g}$
has a unique expression in the form
\begin{equation}\label{pg:normal}
                  \prod_{\varnothing\ne I\subseteq P}(1+x_I),
       \qquad x_I\in L_I ,
\end{equation}
in any fixed order of nondecreasing cardinality. In fact $1+L_I$
is additive, and for homogeneous entries of nonempty colour sets
\[
 [1+x_I,1+y_J]=1+[x_I,y_J].
\]
Every extra associative term repeats a colour. In particular overlapping
sets give a trivial commutator. The formula generates all the indicated
factors, and permits collection in increasing cardinality since
interchanges introduce only higher degrees. Uniqueness follows by
reading the algebra components successively in increasing degree.
The same argument works before taking the top quotient, or for any
finite set of colours with arbitrarily many letters in each.

For $I\subsetneq P$, let $N_I\subseteq L_I$ consist of those $x_I$
for which all brackets
\[
 [x_I,y_{j_1},\ldots,y_{j_{p-|I|}}],\qquad
 \{j_1,\ldots,j_{p-|I|}\}=P\setminus I,\quad y_j\in M_j,
\]
are zero in $L_P$. Put $N_P=0$. Bracketing $N_I$ with a generator
on a new colour gives an element of the next such subspace, by
definition. Jacobi extends this property to every $L_J$.
Consequently the ordered products in \eqref{pg:normal} with
$x_I\in N_I$ form an actor-invariant normal subgroup $N$ of
$B^*$, by the same commutator and collection rules. It meets the
top subgroup trivially. Put
\begin{equation}\label{pg:group}
                 B=B^*/N,\qquad G_{p,n}=B\rtimes S(V),
\end{equation}
using the indicated right conjugation action. Each $1+L_I$
maps into $B$ with kernel $1+N_I$. Thus a homogeneous group
element is detected by bracketing up to the top with elementary
entries of the complementary colours. The base has class exactly
$p$ by \eqref{pg:lie}, and its last lower central subgroup is
central in the split group.

\subsection{Order and exponent}

For a fixed proper set $I$ of at least two colours, expand $x_I$
as a linear combination of left-normed brackets of elementary
entries. Record for each bracket its total profile $s$ and at $s$
the vector
\[
             (\lambda_{i_1}-\lambda_{i_2})X\!\left(\sum c_j\right)
                     \in\Lambda^{\rm even}V .
\]
Sum these data with the given coefficients. They are determined by
the contraction of $x_I$ against all completions, because in
\eqref{pg:lie} the missing entries can prescribe any total profile
and any central sum. Since the units $X(c)$ span the even exterior algebra and the
exterior pairing is nondegenerate, the values on completions
determine each recorded vector. Conversely, the recorded vectors
give all these values by \eqref{pg:lie}. In particular two bracket
expansions of $x_I$ give the same vectors. If $I$ meets $\{1,2\}$, choose the
first two colours with different weights. Varying the profiles and
offsets now realizes the full space of data of dimension
$p^n 2^{n-1}$. If it misses $\{1,2\}$, the dimension is zero.
For a singleton use the same data omitting the weight and choose
the first complementary colour with different weight to detect them.
Thus each singleton also contributes $p^n 2^{n-1}$ dimensions.

There are $3\cdot2^{p-2}-3$ proper sets of size at least two
meeting $\{1,2\}$. Formula \eqref{pg:normal} and the one-dimensional
top give the order in Theorem~\ref{pg:main}. If $|I|,|J|\ge2$,
the bracket of $L_I,L_J$ has zero image in $B$. To see this for
disjoint sets, expand simple Lie monomials in both factors.
In a product of the two, the weight of the first colour is independent
of the order in the second factor, whose coefficient sum is zero.
The same holds in the reverse order and on appending complementary
entries by successive brackets, since the coefficient sum of the
bracket is also zero. Thus all completions vanish, including the
top when $I\cup J=P$. This proves metabelianity. Finally take
an actor of nonzero profile times a generator of
one colour indexed by the identity. Its $p$-th power in the base has that colour's
row nonzero at $p$ distinct profiles. This power has order
$p$. Since both base and actors have exponent $p$, the exponent
of the extension is exactly $p^2$.

The case $p=3$ will be compared with the odd-dimensional
construction in Theorem~\ref{cl:main}. The formulas above
already apply in that case without modification.

\subsection{The kernel of the coefficient action}

The lower central subgroup $\gamma_t B$ is generated by the
homogeneous factors on at least $t$ colours. This follows from
generation of the factors by brackets and from the degree bound
on products of commutators. On a surviving proper factor of
size $t$, a central actor $(0,c)$ multiplies the recorded
exterior data by $X(tc)$. On the top it acts trivially.
For $U=\mathbb F_p^r$ define
\[
 J_r=\ker\big(\mathbb F_p[\Lambda^2 U]\longrightarrow\Lambda^{\rm even} U,
                                  \quad [c]\longmapsto X(c)\big).
\]
Under any actor substitution $S(U)\to S(V)$, this ideal
annihilates every lower central factor of $B$.
Indeed $X(t(\Lambda^2 f)c)$ is obtained from $X(c)$ by
applying $\Lambda f$ and multiplying exterior degree $2j$
by $t^j$. The action on the top uses only augmentation.

In particular, for the relatively free group $F_r(\mathcal W)$
of any $\mathcal W\subseteq\mathcal A_p$, put
$K=F_r(\mathcal W)^p\gamma_3(F_r(\mathcal W))$.
Then $K/K'$ has exponent dividing $p$ and is annihilated
by $J_r^p$ through its natural $S(U)$-action.
To see this with ordinary identities, lift the central actors
to words in the old variables. A coefficient operates on a
group element by a fixed ordered product of its conjugates
by these lifts, with the indicated residue powers.
Each application of a member of $J_r$ maps $\gamma_t B$
into $\gamma_{t+1}B$, since base components of the lifts act
trivially on the factor. Thus any $p$ successive applications
to a value of $a^p[b,c,d]$ give one in every split group.
These identities transfer to $\mathcal W$, and on $K/K'$
the operators act by their group-algebra coefficients. The
indicated verbal values generate $K$ and have order dividing
$p$. This proves the assertion.

\subsection{Testing independent brackets}

Use $r$ old variables with free actors $S(U)$, $U=\mathbb F_p^r$.
The positions $1,\ldots,p$ of the independent inputs are called
\emph{slots}. A slot can be assigned any colour. Set
$K_p(G)=G^p\gamma_3(G)$ and $u=a^p[b,c,d]$.
Use copies $u_j$ with disjoint private variables, also disjoint from
the old variables. These copies have values in $B$ in the split
groups. By a polarized word we mean any product
\begin{equation}\label{pg:polarized}
 \prod_{\pi,\boldsymbol g}
 [u_{\pi(1)}^{g_{\pi(1)}},u_{\pi(2)}^{g_{\pi(2)}},\ldots,
                         u_{\pi(p)}^{g_{\pi(p)}}]^{\,c_{\pi,\boldsymbol g}}
\end{equation}
with $\pi$ a permutation of slots, $g_j\in S(U)$, and
$c_{\pi,\boldsymbol g}\in \mathbb F_p$. Use fixed word lifts of actors
and integer representatives of the exponents. On the split groups
the brackets are scalar, multilinear on base first rows, and
independent of these choices. Common right translation of the
shifts is immaterial by centrality. Normalize each term on the
right by $g_p^{-1}$, so $g_p=1$, and combine equal terms.
Write the normalized shifts as $g_j=(v_j,d_j)$.

Let $P_0$ be the subspace of $\mathbb F_p^p$ on which the coordinate sum
is zero. With standard vectors $f_j$ in the ambient \emph{slot} space $\mathbb F_p^p$
put $D=P_0/\mathbb F_p(f_1+\cdots+f_p)$. A bar on a vector of $P_0$
denotes its image in $D$. At each profile $s\in U$ and each
$I\subseteq\{1,\ldots,p-2\}$ form the test
\begin{equation}\label{pg:moments}
 \sum_{\pi,\boldsymbol g\,:\,\sum_j v_j=s}
 c_{\pi,\boldsymbol g}\,\overline{f_{\pi(1)}-f_{\pi(2)}}\otimes
 \left(X\!\left(\sum_j d_j\right)\wedge
                         \bigwedge_{j\in I}v_j\right)=0
 \quad\text{in }D\otimes\Lambda U .
\end{equation}
Use increasing order in the wedge, with empty product one.
The space $D$ has dimension $p-2$, and the permutation action on it
is irreducible. To see this, take a nonzero class and represent it by
a vector in $P_0$. Two of its coordinates must differ, since a
constant vector represents zero. Subtracting its image under the
transposition of these coordinates gives a nonzero multiple of a
coordinate difference in $D$. The orbit of this difference spans $D$.

\begin{lemma}\label{pg:test}
The word \eqref{pg:polarized} holds in $\mathcal A_p$ exactly
when all of \eqref{pg:moments} hold. The same tests characterize
vanishing when the slots are arbitrary base entries. For arbitrary
base entries and pure old actors it suffices to check one even
dimension $n\ge r+p-3$. For private verbal inputs as in
\eqref{pg:polarized} one even dimension $n\ge r+\max(p-3,3)$ suffices.
\end{lemma}

\begin{proof}
\emph{Evaluation.} Fix an actor specialization $(f,\kappa)$, and start slot $j$
at the basis index $(b_j,z_j)$ of colour $i_j$. Any repetition
of a colour gives zero. Otherwise the colours run through all of $P$.
In a block with $\sum v_j=s$ the support condition is
$\sum b_j+fs=0$. On that support the central sum is
\[
 Z+(\Lambda^2 f)\sum_j d_j+
       \tfrac12\sum_{j=1}^{p-2}(b_j-b_{p-1})\wedge fv_j,
 \qquad
 Z=\sum_j z_j+\kappa(s)+\tfrac12 b_{p-1}\wedge fs .
\]
This uses $v_p=0$ and eliminates $v_{p-1}$. The exterior unit
of the final sum of simple bivectors expands as a product of
$p-2$ factors $1+\tfrac12(b_j-b_{p-1})\wedge fv_j$.
For each selected subset $I$, moving the $fv_j$'s to the right
introduces a sign depending only on $|I|$.
The colour factor in \eqref{pg:lie} is evaluation of
$\overline{f_{\pi(1)}-f_{\pi(2)}}$ by the covector
$(\lambda_{i_1},\ldots,\lambda_{i_p})$. Such covectors are
all coordinate differences and separate $D$.
This proves sufficiency on basis rows, hence on arbitrary base
entries, including at specializations merging several profiles.

\emph{Recovery of the moments.} Embed $U$ into the first $r$ axes and take
$\kappa=0$. Choose $\sum b_j=-fs$ for a specified block.
The vectors $\beta_j=b_j-b_{p-1}$ for $j\le p-2$ can be
arbitrary by taking $b_{p-1}=0$ and adjusting $b_p$.
The offsets allow any $Z$. For a specified $I$ give each
$\beta_j$, $j\in I$, either zero or a prescribed basis vector,
keeping the other $\beta_j$'s zero. Inclusion-exclusion singles
out the coefficient for $I$, multiplied by the wedge of the
prescribed vectors and an invertible scalar.

If the test at $I$ fails, choose a colour assignment detecting a
nonzero monomial of degree $d$ in its exterior coefficient.
Here $d\le r$ and $d\equiv |I|\pmod 2$. Thus $d+|I|$
is even and at most $r+p-2$, so $d+|I|\le n$ for every
even $n\ge r+p-3$. Choose $|I|$ distinct basis vectors
avoiding this monomial. Its product with their wedge survives
without cancellation, since a different surviving monomial
cannot give the same union of indices. The resulting even
element is detected by varying $Z$, by the perfect pairing.
This proves the dimension bound for unrestricted inputs.

\emph{Realization by verbal inputs.} Take three independent new axes outside
$fU$. Assign one of them to each slot, using each at most
$(p-1)/2$ times, possible since $3(p-1)/2\ge p$.
Write $\eta_j$ for the pure actor on the axis assigned to slot $j$.
In slot $j$ take
$[1+b_{i_j,(b_j,z_j)},\eta_j,\eta_j]$, a value of $u_j$ in the
split group, with the unit read in $B$. Its row is the specified
basis row times $(\eta_j-1)^2$ in the actor group algebra.
The summands have shifts by $0,1,2$ multiples of the new
axis, and the initial coefficient is one. The sum of initial
profiles is in $fU$. The total added coordinate on each new
axis, read as a nonnegative integer, is at most $p-1$.
Hence the only combination satisfying the support condition uses the initial term in every slot.
This realizes the same detection with private inputs.
\end{proof}

\subsection{Reconstructing arbitrary laws}

The preceding tests apply to brackets with independent inputs. To
apply them to an arbitrary word, we attach a separate variable $Y_j$
to each new base entry. Successive differences isolate the contribution
involving all these entries. We can then bracket with the missing
colours and apply the defining equations of $N_I$.

Fix an ordinary word $w(X_1,\ldots,X_r)$. For an ordered list of
length $t$ choose a destination $\nu(j)\in\{1,\ldots,r\}$
for each entry $j$. For $T_0\subseteq\{1,\ldots,t\}$ replace
$X_i$ by
\[
 X_i\prod_{j\in T_0\,:\,\nu(j)=i} Y_j
\]
in increasing order. Write $d_{T_0}$ for $w(X)^{-1}$ times
the substituted word, so $d_\varnothing=1$.
Choose an order on subsets refining cardinality, and recursively
define $E_{T_0}$ by
\[
 d_{T_0}=\prod_{R\subseteq T_0}E_R,\qquad E_\varnothing=1,
\]
in that order. For example, if $\{1\}$ precedes $\{2\}$, then
$E_{\{1,2\}}=(d_{\{1\}}d_{\{2\}})^{-1}d_{\{1,2\}}$.
In general $E_{T_0}$ is the last factor.
Setting any one $Y_j$, $j\in T_0$, to one makes $E_{T_0}=1$.
Indeed all preceding factors involving $j$ disappear by
induction and the others give $d_{T_0\setminus\{j\}}$.

There is an exact formal version of this deletion property.
Move all old letters left in the substituted word. After
cancellation against $w(X)^{-1}$, the result is a product
of $Y_j^{\pm1}$ conjugated by words in the old letters alone.
The list of these conjugators and the order on the surviving
letters are unchanged on deleting any $Y_j$, since the old
letters are unchanged. Equivalently at a positive occurrence of
$X_i$ the inserted product is conjugated by the old suffix,
and at an inverse occurrence its inverse is conjugated by
$X_i^{-1}$ times the old suffix. Regard the shifted letters as
abstract generators tagged by their entry $j$ and their conjugator.
The same recursion then proves deletion in the free group on
these tagged letters.

Write $E=E_{\{1,\ldots,t\}}$. Substitute units $1+Z$ for the
abstract tagged letters, first in the free associative algebra
truncated above degree $p$. Every nonconstant term of $E$
contains each of the $t$ entry tags, by formal deletion.
For $t\le p$ its degree-$t$ part is therefore multilinear
in the tags and is a sum of left-normed Lie brackets using
each tag once. To justify the Lie assertion, temporarily discard
words with a repeated tag. The degree-$t$ part above survives
unchanged, and the argument for \eqref{pg:normal}, using tags
as colours and taking no scalar quotient, expresses the group
word as ordered homogeneous Lie factors. All factors on fewer
than $t$ tags are trivial by deletion. This proves the assertion
without dividing by $t!$. For $t>p$ the truncated expression
is one. These arguments apply to arbitrary substitutions of
positive-degree algebra elements for the formal $Z$'s. In
degree $t$ only their degree-one parts enter.

For $1\le t\le p$, complete $E$ by bracketing on the right
with $p-t$ further independent inputs $Y_{t+1},\ldots,Y_p$,
using $E$ itself if $t=p$. On every $G_{p,n}$ with base
inputs, this completion is a product of length-$p$ brackets
of the shifted inputs, each input used once. Indeed lift the
base elements to $B^*$ and the old elements to the split
extension of $B^*$. The preceding calculation in $T$
applies. Each successive commutator takes the Lie bracket
of the lowest possible degrees, while terms of higher degree
eventually exceed $p$. Conjugation of a degree-one input
by an old word acts on that degree by its actor alone. These
statements descend to $B$. In particular replacing all $Y_j$
by private $u_j$ makes the completion equal throughout
$\mathcal A_p$ to an ordinary word of the form
\eqref{pg:polarized}, with $r$ old actors.

\begin{lemma}\label{pg:reconstruct}
An ordinary word $w$ is a law of $\mathcal A_p$ if and only if
its free actor image is one and all its completed expressions just
constructed, for $1\le t\le p$ and all destination lists, vanish
on independent base entries with pure old actors in the split groups.
\end{lemma}

\begin{proof}
Necessity follows by substitution, and by the pure actor subgroups
in arbitrarily large ranks. For sufficiency fix pure actors for the
old variables. Each input in the split group has the form of its
pure actor followed by a product of single-colour elementary units
or their inverses. Write those products as a single ordered list
with destinations, preserving the order within every input.
We prove that $d_{T_0}=1$ on every such list by induction on
its length, starting with the empty list. All the factors on
proper subsets are then trivial, so it suffices to check $E$.

In the chosen lifts, every translated entry remains supported
on its own single colour because the old actors are pure.
If a colour repeats in the list, every nonconstant monomial
has a repeated colour by deletion, and is zero in $T$.
This also covers lists of length greater than $p$. Otherwise
the expression has only its degree-$t$ part, since each colour
must occur exactly once. It is $1+x_I$ with $x_I\in L_I$
for the set $I$ of colours in the list. Its completions vanish
by hypothesis. For a proper subset $I$ this puts $x_I$ in
$N_I$, since the top component survives the quotient unchanged.
For $I=P$ it gives $x_I=0$ directly. Thus $E=1$ in $B$.
The original pure actor word is one, so the word vanishes on all
inputs.
\end{proof}

\begin{proof}[Completion of the proof of Theorem~\ref{pg:main}]
Suppose $w$ holds in one group of even dimension $n\ge r+p-3$.
The embedded free actor group on $r$ axes forces its actor
image to be one. Its completed expressions vanish there on
arbitrary base inputs by ordinary substitution and recursion.
Lemma~\ref{pg:test}, applied with unrestricted base inputs, shows
that these expressions vanish in every even dimension. By
Lemma~\ref{pg:reconstruct}, $w$ is a law of $\mathcal A_p$.
The reverse implication follows from $G_{p,n}\in\mathcal A_p$.
This gives the asserted equality of the two law subgroups in rank $r$.

The algebras, subspaces and group quotients defining $G_{p,n}$ can
all be computed by finite enumeration. Thus one can decide if $w$
is a law by testing all $r$-tuples of this single finite group.
Evaluation on the same tuples embeds $F_r(\mathcal A_p)$ in a finite
direct power of $G_{p,n}$. This proves local finiteness.

Finally let $\mathcal W\subseteq\mathcal A_p$ have the same
polarized identities, and let $w$ be any law of $\mathcal W$.
In $\mathcal W$ the word
\[
              [[w,u_1],u_2,\ldots,u_p]
\]
vanishes. Throughout $\mathcal A_p$ this word equals the
polarized expression given by the first-slot difference
$1-\overline w$, where $\overline w\in S(U)$ is the free
actor of $w$. Indeed $[w,u_1]$ has first row the unshifted
row minus its translate by $w$. This polarized identity
therefore holds in $\mathcal A_p$. The empty-subset test
in \eqref{pg:moments} forces $\overline w=1$. A nonzero
profile would separate the two terms into distinct blocks, and
a central offset is detected in exterior degree two. Here
$\overline{f_1-f_2}\ne0$ for all odd $p$.

Every completed expression for $w$ with private inputs is a law
of $\mathcal W$ by ordinary substitutions, group products
and bracketing. Its equality in $\mathcal A_p$ to the associated
polarized word implies that the latter is also a law of
$\mathcal W$, hence of $\mathcal A_p$. Lemma~\ref{pg:test}
extends the resulting tests to arbitrary base inputs. No assumption
is needed that the input units in a reconstruction are themselves
values of $u$. Lemma~\ref{pg:reconstruct} proves $w$ throughout
$\mathcal A_p$. Thus $\mathcal W=\mathcal A_p$, as required.
\end{proof}

\subsection{A sufficient condition for the Specht property}

The following application uses the argument of
Theorem~\ref{gp:specht}. It allows class $p$ with a bound
on the number of central differences in a length-$p$ bracket.

\begin{theorem}\label{pg:cutoff}
Suppose $\mathcal W\subseteq\mathcal A_p$ satisfies, for some
$b\ge0$, the ordinary identity
\begin{equation}\label{pg:bounded}
 [[u_1,h_1,\ldots,h_b],u_2,\ldots,u_p]=1,\qquad h_i=[x_i,y_i],
\end{equation}
using mutually disjoint variables. For $b=0$ read the inner
entry as $u_1$. Then $\mathcal W$ is Specht.
\end{theorem}

\begin{proof}
The same identity with the $b$ consecutive brackets applied
to any one slot holds in $\mathcal W$. Indeed throughout
$\mathcal A_p$ these words have equal values, since each
central actor difference on any base first row multiplies
the factor in \eqref{pg:lie} by the same $X(c)-1$, where
$(0,c)$ is the actor of that commutator.

Use a finitely based envelope given by these $p$ laws,
$[u_1,\ldots,u_p,z]=1$, $u^p=1$, and $p$ nested
conjugate-product operators on $u$ from a basis of $J_4$,
with independent variables, setting the result equal to one.
It contains $\mathcal W$ by the calculation of the action above,
and contains $\mathcal T_p$. In its countably generated free
group $F$, put $K=K_p(F)$ and $Z=\gamma_p K$.
The subgroup $Z$ is central by the product rules on the
conjugation-stable generating set of $u$-values. It is elementary
abelian by multilinearity on the lower central grades. The
quotient $F/Z$ is relatively free in the envelope with the
additional law $[u_1,\ldots,u_p]=1$. Its verbal subgroup
has class at most $p-1$ and its first factor is annihilated
in rank $r$ by $J_r^p$, since the specializations of $J_4$
generate $J_r$ as proved for Theorem~\ref{gp:specht}.
Take an ascending chain of fully invariant normal subgroups
of $F$. Its images in $F/Z$ are fully invariant, since an
endomorphism there lifts by choosing representatives for the
images of the free generators. The union of the images defines a
subvariety: pull it back to the absolutely free group and use
the deduction argument of Section~\ref{intro:section}. By
Theorem~\ref{gp:specht} this subvariety has a finite basis.
The images of its basis words all occur at one stage, which
therefore equals the union.

For $b=0$, $Z=1$. For $b>0$ we show stabilization of
intersections with $Z$. Write $P_r=\mathbb F_p[\Lambda^2 \mathbb F_p^r]$,
let $I_r$ be its augmentation ideal, and $A_r=\mathbb F_p[S(\mathbb F_p^r)]$.
In rank $r$ the layer $Z$ is covered by the direct sum
of copies of
\[
                      (A_r/I_r^b A_r)^{\otimes p}
\]
on $p$ ordered choices of relators $x_i^p,[x_i,x_j]^p,
[[x_i,x_j],x_l]$. The map brackets these $p$ shifted
relators. Indeed they normally generate $K$ and the
length-$p$ bracket is multilinear on their first rows.
The slot bounds apply to arbitrary rows by linearity and
conjugation of the generating $u$-values, and the elementary
central differences generate $I_r$.

Filter this cover by total central augmentation degree, at most
$p(b-1)$. On taking the grades, the same relator and actor
substitutions as in the proof of Theorem~\ref{gp:specht} lift
to the cover. Central difference monomials have at most
$2p(b-1)$ marked endpoints and transform on the grades
by the linear action on bivectors. Thus all data apart from
the $p$ abelian profiles consist of bounded ordered marks.
More explicitly, in addition to relators mark the elementary
edges in each position in a fixed monomial order, allowing
repetitions of multiplicity less than $p$. Under a fresh
substitution $x_t\mapsto x_l x_t$, $l<t$, the original
relator and edge term retains coefficient one and copies
the profile letter at $t$ to $l$. Corrections either lower
the relator comparison of that proof or transfer at least one
marked endpoint to $l$, lowering its colexicographic
multiplicity comparison. The same subsequence
argument applies with profile alphabet $\mathbb F_p^p$ and no exterior
bits. Every extra nonzero letter is copied from its matched
last occurrence. The cancellation argument uses only scalar multiples over
$\mathbb F_p$. It requires neither independent multipliers
on the $p$ slots nor averaging over their permutations. This proves stabilization
on the graded inverse images in all ranks simultaneously,
hence on the original intersections by the bounded filtration.
Indeed if $A\subseteq B$ are two terms with the same image in
$F/Z$ and the same intersection with $Z$, each $v\in B$ has
$vZ=aZ$ for some $a\in A$. Then $a^{-1}v\in B\cap Z=A\cap Z$.
Hence the chain stabilizes in $F$. Taking successive closures
of basis candidates as in Section~\ref{gp:section} proves
absolute finite basability for all subvarieties of the envelope.
\end{proof}

\section{Proper subvarieties of \texorpdfstring{$\mathcal B_p$}{Bp}}
\label{cl:section}

We return to the groups $O_{p,n}$, where $n$ is odd. The value of
\eqref{cl:phi} on a bracket of length $p$ involves the difference
of the first two profiles. We express this difference as a slot
weight in a Clifford algebra. Translating and permuting the slots
then yields the bound \eqref{pg:bounded} for each proper subvariety.

\begin{theorem}\label{cl:main}
For every odd prime $p$ the variety $\mathcal B_p$ of
Section~\ref{intro:section} is contained in $\mathcal A_p$, and
each proper subvariety of $\mathcal B_p$ is Specht. The inclusion is strict for $p\ge5$, and
$\mathcal B_3=\mathcal A_3$. The groups $O_{p,n}$ of Section~\ref{intro:section}
are indexed by positive odd dimensions and have exponent $p^2$ and order
\[
 p^{\,n+\binom n2+(2^p-2)p^n2^{n-1}+1}.
\]
For every $r\ge1$ and odd $n\ge r+p-3$,
\[
 \operatorname{Id}_r(\mathcal B_p)=\operatorname{Id}_r(O_{p,n}).
\]
\end{theorem}

\subsection{Verification of the construction}
Take $n$ positive and odd, $V=\mathbb F_p^n$, and return to
the algebra $T^*$ of Section~\ref{intro:section}.
The collection argument for \eqref{pg:normal} applies before
taking any quotient in length $p$. In particular $1+L_I\subseteq B^*$.
On a left-normed Lie bracket the functional \eqref{cl:phi} takes the value
\begin{equation}\label{cl:lie}
 \mathbf 1_{\sum a_j=0}
      \operatorname{top}_n\!\left((a_1-a_2)\wedge
                     X\!\left(\sum_j c_j\right)\right).
\end{equation}
Indeed the first bracket gives the difference, and all terms
beginning with a later entry sum to zero by the zero coefficient
sum of a Lie bracket. Common right translation preserves
\eqref{cl:lie}. It preserves the profile difference and on the
support adds zero to the total central coordinate. The restriction
of $\Phi$ to $L_P$ is therefore invariant. It is nonzero, since the
first profile difference can be a basis vector, the remaining
profiles can enforce sum zero, and the central sum can be a sum of
elementary bivectors pairing the complementary axes.

If $x\in N_I$ and $j\notin I$, every completion of
$[x,b_{j,g}]$ is already a completion of $x$. Thus
$[x,b_{j,g}]\in N_{I\cup\{j\}}$. For $j\in I$ the bracket
is zero. Jacobi now gives stability under bracketing with
any Lie monomial, by induction on its length. Translation
permutes all lists of complementary entries and preserves
$\Phi$ on $L_P$, so it preserves each $N_I$. The ordered products of the $1+N_I$ consequently form an
actor-invariant normal subgroup of $B^*$. Write $B$ for the quotient.
The quotient in length $p$ is taken in the group on the Lie subspace,
so invariance of the restriction of $\Phi$ to $L_P$ suffices.
The surviving top group is central and is identified with $\mathbb F_p$ by
$\Phi$. A homogeneous element in any other component is detected
modulo $N_I$ by its completions to this top group.

To see that $B$ has exponent $p$, take $1+x\in B^*$. Its $p$th
power is $1+x^p$. This has only a possible term of length $p$ and
that term lies in $L_P$ by the ordered decomposition. In computing
$\Phi(x^p)$, fix one degree-one elementary entry from each colour.
The sum of the first-profile weights over their orderings is
$(p-1)!\sum a_j$, zero on the support. Thus every $p$th power
disappears in $B$.

For the order, take a proper colour set $I$ of size at least two.
For each left-normed bracket on this set record its total profile
$s$ and, at $s$, the odd exterior element
$(a_1-a_2) X(\sum_j c_j)$. Extend the data linearly to sums of
brackets. The data determine all completions by \eqref{cl:lie}.
Conversely, the remaining entries select any one $s$ and supply
any complementary central sum. Perfect pairing with the even
exterior algebra recovers the recorded data from the completions.
This proves they are well defined on $L_I$ with kernel $N_I$.
For any prescribed $s$, the difference $a_1-a_2$ can be
arbitrary, even for two entries alone since $2$ is invertible.
Products of such vectors with arbitrary $X(c)$ span the odd
exterior algebra. For $|I|=1$, record just $X(c_1)$ at profile
$a_1$. Completions can then prescribe any first difference,
any remaining central sum and the necessary remaining profile
sum, since there are at least two complementary entries.
These tests separate the even exterior data in the singleton
component.

Thus each of the $2^p-2$ nonempty proper colour sets contributes
$p^n2^{n-1}$ dimensions. The top contributes one. This proves
the order formula by \eqref{pg:normal}. In particular, the
$p$th power of a basis actor times an elementary lift at
the identity index has nonzero singleton data at $p$ distinct profiles. This
gives exponent $p^2$ in $O_{p,n}$.

\subsection{Exterior and Clifford coefficients}

Recall the slot space $D=P_0/\mathbb F_p\mathbf 1$ from
\eqref{pg:moments}, where $P_0\subset \mathbb F_p^p$ consists of the vectors
with coordinate sum zero and $\mathbf 1$ has every coordinate equal
to one. The standard dot product descends to a nondegenerate
symmetric bilinear form $\langle\ ,\ \rangle$ on $D$, since
$P_0^\perp=\mathbb F_p\mathbf 1$. Put $d=\dim D=p-2$ and set
\[
 c_{ab}=\overline{f_a-f_b}\in D\qquad(a\ne b).
\]
These vectors span $D$ and have squared norm two.

We use the exterior representation of a Clifford algebra
as in Chevalley \cite{Chevalley}. We give the required
formulas with our normalization. Use the Clifford algebra
$L$ of $D$ with relations
\[
 xy+yx=\langle x,y\rangle 1\qquad(x,y\in D).
\]
In particular $c_{ab}^2=1$. An orthogonal basis $z_1,\ldots,z_d$ of $D$ is given by
\[
 z_j=\overline{f_1+\cdots+f_j-j f_{j+1}}
                 \qquad(1\le j\le p-2).
\]
For $i<j$ the $i$ positive coordinates of $z_i$ cancel its
coordinate $-i$ in the dot product with $z_j$. The norm of
$z_j$ is $j(j+1)\ne0$ in $\mathbb F_p$. Thus the $d$ vectors
are independent in the quotient and form a basis. They are units, with
$z_j^2=\langle z_j,z_j\rangle/2$. The products $z_J$ for subsets
$J\subseteq\{1,\ldots,d\}$ in increasing order, including $1$,
are a basis. Indeed the relations give spanning. For independence
let $x$ act on $\Lambda D$ by exterior multiplication by $x$ plus
one half of contraction by $\langle x,-\rangle$. The
anticommutator of the operators for $x$ and $y$ is
$\langle x,y\rangle$ times the identity, by the exterior product
rule for contraction. The $z_J$ send $1$ to the corresponding
distinct basis wedges. Write $\operatorname{sc}$ for the coefficient
of $1$ in $L$. The pairing $\operatorname{sc}(ab)$ is nondegenerate,
since on the $z_J$ it is diagonal with nonzero entries. The parity
of $z_J$ is $|J|$ modulo two.

For a vector space $U$ use the ordinary tensor product algebra
$\Lambda U\otimes L$, so that its two factors commute. For
$v\in U\otimes D$ define
\begin{equation}\label{cl:lift}
 R(v)=\sum_{j=0}^d\frac{v^j}{j!}
     =\prod_{j=1}^d(1+v_j z_j),\qquad
 v=\sum_j v_j\otimes z_j .
\end{equation}
We suppress tensor and wedge symbols in products. The equality
holds because the $v_j z_j$ commute and square to zero, and $d<p$.
In particular $R$ is intrinsic and commutes with orthogonal
transformations on $D$ and linear maps on $U$. For $v,w\in U\otimes D$
write $\langle v,w\rangle_\wedge\in\Lambda^2 U$ for the pairing of
the $D$ factors together with the ordered wedge of the $U$ factors.
One has
\begin{align}
 R(v)R(w)
   &=X\!\left(\tfrac12\langle v,w\rangle_\wedge\right)R(v+w),
      \label{cl:mult}\\
 2\operatorname{sc}\bigl(R(v)x\bigr)
   &=\langle v,x\rangle\in U\qquad(x\in D), \label{cl:linear}
\end{align}
extending $\operatorname{sc}$ by linearity over $\Lambda U$. For
\eqref{cl:mult} group the factors with equal basis index. Their
product is
\[
 (1+\tfrac12\langle z_j,z_j\rangle v_jw_j)
       (1+(v_j+w_j)z_j).
\]
Multiply these expressions and use multiplicativity of $X$ on sums.
In \eqref{cl:linear} only the terms with one basis index contribute.

\subsection{Tests on independent inputs}

To use the form on $D$ we need $p$ shifts whose profiles sum
to zero. This costs no generality. In a polarized word
\eqref{pg:polarized} with original actor space $U=\mathbb F_p^r$, collect
terms with the same sum $s=\sum_j v_j$. For each block separately, left
multiply the shift of slot $p$ by $(-s,0)$. This is an invertible
change of the starting entry in that slot when testing the block.
Denote the resulting shifts by $(v_j',d_j')$. Since $\sum v_j'=0$,
the list $(v_j')_j$ determines $v\in U\otimes D$, by taking its
class modulo constant lists. Define
\begin{equation}\label{cl:test}
 \Theta_s=\sum_{\pi,\boldsymbol g\, :\, \sum v_j=s}
       c_{\pi,\boldsymbol g}\,
       X\!\left(\sum_j d'_j\right) R(v)c_{\pi(1),\pi(2)}
       \quad\in\Lambda U\otimes L .
\end{equation}
The sum of exterior parity and Clifford parity is odd in every
term. The formula allows unnormalized shifts. Common right
translation of the original shifts leaves $s$ unchanged and
acts by the same common right translation after the change in
slot $p$. At total zero it changes neither the class $v$ nor
the sum of the offsets.

\begin{lemma}\label{cl:criterion}
The polarized word is a law of $\mathcal B_p$ exactly when every
$\Theta_s$ vanishes. These tests also characterize vanishing on arbitrary
base inputs and pure actors. For this latter version it suffices
to test any odd dimension $n\ge r+d-1$.
\end{lemma}

\begin{proof}
First consider a block already moved to total zero. Under an
actor specialization $(f,\kappa)$ from $S(U)$ to $S(V)$ the
offsets added by $\kappa$ sum to zero. Take starting rows of distinct
colours, whose profiles $b_j$ sum to zero and whose central
coordinates sum to $Z$. Write $b\in V\otimes D$ for the class
of the starting profiles. The central shear of the block is
$\tfrac12\langle b,fv\rangle_\wedge$, and the first profile
difference is $\langle b+fv,c_{\pi(1),\pi(2)}\rangle$. Therefore
\eqref{cl:lie}, \eqref{cl:mult} and \eqref{cl:linear} give the
scalar for the block as
\begin{equation}\label{cl:eval}
 2\operatorname{top}_n\!\left(
 X(Z)\operatorname{sc}\!\left(R(b)(\Lambda f\otimes 1)\Theta_s\right)
 \right).
\end{equation}
Starting profiles of nonzero sum or repeated colours give zero.
Indeed, writing $g_j$ for the original shifts and $s$ for their
profile sum, the new last shift is $(-s,0)g_p$. If $h_p$ is
its original starting index and $\psi$ is the actor specialization,
use $h_p\psi(s,0)$ as the new starting index. The product is still
$h_p\psi(g_p)$, including its central coordinate. This change of
starting index is made separately in each block. Thus vanishing of all $\Theta_s$ suffices even if several old
profiles merge under $f$.

For necessity, embed $U$ in the first $r$ axes and take $\kappa=0$.
Choose the initial sum to select just the block $s$. After the
change in its starting entry the sum is zero, and both $b$ and
$Z$ in \eqref{cl:eval} can be prescribed arbitrarily. Write
$\Theta_s=\sum_J t_J z_J$ on the orthogonal basis. If $t_J\ne0$,
choose an ordered basis wedge $e_H$ with nonzero coefficient
in $t_J$. The integer $|H|+|J|$ is odd and at most $r+d$,
so an odd $n\ge r+d-1$ has at least this many axes.
Choose $|J|$ axes $A$ disjoint from $H$ and match them in
increasing order with $J$. Denote the axis matched with $j$
by $a_j$. The complementary set $E$ of $H\cup A$ has even
size. Since the units $X(Z)$ span the even exterior algebra,
we may take a linear combination of tests with multiplier $e_E$.

In \eqref{cl:eval} take $b=\sum_{j\in I}a_j z_j$ for
$I\subseteq J$ and sum with signs $(-1)^{|J|-|I|}$.
The surviving term of $R(b)$ is $e_Az_J$. The scalar pairing
with $z_J$ kills every Clifford coefficient other than $t_J$.
In $e_E e_A t_J$ only the coefficient of $e_H$ can contribute
to the volume. Its multiplier is
\[
  \pm 2\operatorname{sc}(z_J^2)
  =\pm 2\prod_{j\in J}\frac{j(j+1)}2\ne0 .
\]
Thus the test recovers each individual coefficient, including
the cases where $H$, $J$ or $E$ is empty.

For private verbal inputs, take $n$ odd and at least
$r+\max(p-3,3)$. As in Lemma~\ref{pg:test}, distribute $p$
slots over three new axes outside $fU$, assigning each axis
to at most $(p-1)/2$ slots. In slot $j$ take
$[1+b_{i_j,g_j},\eta_j,\eta_j]$ for the actor $\eta_j$ on its assigned
axis. In the original, untranslated block the prescribed
initial sum lies in $fU$. On each new axis the integer sum of
the exponents selected from the expansions of $(\eta_j-1)^2$
lies between zero and $p-1$. Thus the only terms meeting the
profile condition come from the initial coefficient one in
every slot. This gives the same independent tests.
\end{proof}

\subsection{Ordinary identities and inclusion}

For normalized shifts with $g_p=1$, the change in slot $p$ adds
no central offset. One may represent the resulting class $v$ by
the unique list with last profile zero, by adding $s$ to every
entry. In the basis $c_{j,p-1}$ of $D$ for $1\le j\le p-2$ this gives
\[
 v=\sum_{j=1}^{p-2}(v_j+s)\otimes c_{j,p-1}.
\]
Expanding \eqref{cl:lift} shows that all terms of \eqref{cl:test}
are linear combinations of the moments \eqref{pg:moments},
with possible additional exterior multiplication by $s$ and
Clifford multiplication on the slot weights. Indeed a repeated
$v_j$ in the exterior part gives zero, and the remaining factors
can be put in increasing order. Thus every polarized law of
$\mathcal A_p$ holds in $\mathcal B_p$.

The proof of Lemma~\ref{pg:reconstruct} applies to the groups
$O_{p,n}$. We specify why the use here of a quotient of the top
\emph{Lie} space suffices. Before imposing any relations in $N_I$,
the recursive difference of a word on $t$ entries with specified
destinations has no tensor term omitting any entry tag. This is
the formal deletion argument of that lemma. For $t\le p$ the
degree-$t$ term is a sum of Lie brackets using each tag once,
and for $t>p$ the difference is one. The calculation takes
place in $T^*$. On completing a difference by $p-t$ further
brackets, the only possible nonconstant term is in $L_P$ and its
image in $B$ is given by \eqref{cl:lie}. Thus the same formal
ordered polarized expressions compute all completions. Conversely,
on a list of single-colour inputs at pure old actors, any repeated
colour makes the full difference trivial by deletion. With
distinct colours the full difference lies in $1+L_I$ for their
colour set $I$. Triviality of all completions puts it in $1+N_I$,
also when $I=P$. Induction on the length of the list then
recovers the word at every input, provided its actor is trivial.

It follows that $\mathcal B_p\subseteq\mathcal A_p$. In fact, any
law of $\mathcal A_p$ has trivial actor and all its completions
have zero moments. The preceding comparison and
Lemma~\ref{cl:criterion} let us reconstruct that law in
$\mathcal B_p$. The same reconstruction proves the rank bound
of Theorem~\ref{cl:main}. If a word on $r$ variables holds in
one $O_{p,n}$ of the indicated dimension, it has trivial free
actor and all its completions vanish there on arbitrary base
inputs. Lemma~\ref{cl:criterion} transfers them to every odd
dimension.

Every proper subvariety $\mathcal W\subsetneq\mathcal B_p$ has
an additional polarized law. Indeed if it has the same polarized
laws, apply the argument of Theorem~\ref{pg:main} to any law
$w$ of $\mathcal W$. The first-slot difference $1-\overline w$
with bracket order $1,2,\ldots,p$ is a polarized law of
$\mathcal W$ by the test $[[w,u_1],u_2,\ldots,u_p]$. The
coefficient at total zero in \eqref{cl:test} is $c_{12}$ if
$\overline w$ has nonzero profile. For a central actor
$\overline w=(0,h)$ it is $(1-X(h))c_{12}$. Thus $\overline w=1$,
since $c_{12}$ is a unit and exterior degree two detects $h$.
The completed differences with private inputs are ordinary
consequences of $w$ in $\mathcal W$ and equal their polarized
expressions in $\mathcal B_p$. Hence the polarized expressions
hold in $\mathcal B_p$. By Lemma~\ref{cl:criterion} and
reconstruction, $w$ holds in $\mathcal B_p$, proving the claim.

When $p=3$, $D$ has basis $c_{12}$ and $L$ has basis $1,c_{12}$.
At normalized shifts the factor $R(v)$ equals
$1+(v_1+s)c_{12}$. Every bracket weight is a multiple of
$c_{12}$. Thus \eqref{cl:test} recovers both the empty and
the singleton moment of \eqref{pg:moments}, since $c_{12}^2=1$.
The polarized theories coincide, and Theorem~\ref{pg:main}
gives $\mathcal B_3=\mathcal A_3$.

For $p\ge5$ put $a=c_{12}$, $b=c_{34}$. They are independent
and orthogonal. Use one old actor of profile $u$ and central
coordinate zero. Take a term with first two slots $3,4$ in the
bracket order, with shifts on slots $1,2$ by the actor and its
inverse. Subtract the term without those shifts. Add the same
difference with the two ordered pairs interchanged. In each
bracket the remaining slots may be listed in increasing order.
The total profile is zero and \eqref{cl:test} gives
$u(ab+ba)=0$. In \eqref{pg:moments} the singleton moment for
slot $1$ is $b\otimes u\ne0$. This proves strict inclusion.

\subsection{Bounding iterated commutation in the first entry}

Fix a proper subvariety $\mathcal W\subsetneq\mathcal B_p$.
Choose a polarized law of $\mathcal W$ with some $\Theta_s\ne0$
on the old space $U=\mathbb F_p^r$. We describe operations on coefficients
of such laws. Each operation comes from ordinary substitutions
or linear combinations of the words. Scalar multiplication and
addition of coefficients are allowed because all length-$p$
values here are central of exponent dividing $p$. Left translating
the shift of a slot is implemented by conjugating all private
variables of that slot by a word in the actors. The old actors
can be substituted independently of the private variables.
Two expressions with the same tests are interchangeable in
$\mathcal W$ by Lemma~\ref{cl:criterion}.

\emph{Isolating a profile.} For an old coordinate $i$ and a scalar
$b\in \mathbb F_p$ different from $s_i$, choose two new axes with
elementary bivector $h$. Multiply the old generator $x_i$
by the corresponding new group commutator, and subtract
the original expression with one slot translated by the
$b$th power of this commutator. At each block $s'$ this
multiplies \eqref{cl:test} by
\[
 X(s'_i h)-X(bh)=(s'_i-b)h.
\]
Indeed the profiles are unchanged and the displaced central sum
is $s'_i h$. Apply this for all $i$ and all $b\ne s_i$, using
disjoint new pairs. For $s'\ne s$ a factor with $b=s'_i$ kills that block.
On $s$ the scalar is $\prod_i\prod_{b\ne s_i}(s_i-b)\ne0$.
Wedging with the fresh axes is injective on the old exterior
algebra. Thus only $\Theta_s$ remains nonzero. It has been
multiplied by a nonzero scalar and a product of $r(p-1)$ disjoint
fresh bivectors. Discard all terms in the other blocks. Translate
slot $p$ on the left by $(-s,0)$, so that the remaining test is
now $\Theta_0$ with the same value.

Fix an exterior basis monomial of minimum degree with nonzero
Clifford coefficient in this value. By an actor substitution
with zero central correction, kill all axes outside the monomial
and retain its axes. Such a substitution acts on the exterior
coefficients by the induced exterior map. All other monomials
vanish, since a proper subset of the retained axes would have
smaller degree. We now have, at total zero alone, a test of
the form $A z$, where $A$ is a basis wedge, $0\ne z\in L$
is of definite parity $\epsilon$, and $\deg A+\epsilon$
is odd.

\emph{Left and right multiplication.}
For a vector $x\in D$ and a fresh axis $u$, choose any
representative of $x$ in $P_0$. Translate the shifts on the
left by its coordinate multiples of $u$, with zero offsets.
Their total is zero. More generally, translations of zero total
profile, with class $w\in U\otimes D$ after extending the actor
space and with zero offsets, multiply $\Theta_0$ on the left by
$R(w)$. Indeed the new sum of offsets includes the shear
$\tfrac12\langle w,v\rangle_\wedge$, the new profile list has
class $w+v$, and \eqref{cl:mult} applies. Taking $w=u\otimes x$
and subtracting the untranslated expression yields
\begin{equation}\label{cl:left}
             A z\longmapsto (u\wedge A)\,xz.
\end{equation}

Permuting the private inputs permutes the slots. At total zero
this applies the corresponding orthogonal transformation to
$L$, by the intrinsic definition of $R$. For a transposition
$(a,b)$ put $c=c_{ab}$. The permutation on $D$ sends a vector
$x$ to $x-\langle c,x\rangle c=-cxc$, by the Clifford relation
and $c^2=1$. On the parity-$\epsilon$ part of $L$ it acts by
$z\mapsto(-1)^\epsilon czc$. Follow it by \eqref{cl:left} for
$c$ and multiply by $(-1)^\epsilon$. This realizes right
multiplication by $c$ with the same new exterior factor $u$.
As the $c_{ab}$ span $D$, taking linear combinations on the
same fresh axis realizes
\begin{equation}\label{cl:right}
              A z\longmapsto (u\wedge A)\,zx
              \qquad (x\in D).
\end{equation}

\emph{Extraction of a single coefficient.} Choose $J$ of greatest
cardinality among the subsets for which
the coefficient of $z_J$ in $z$ is nonzero. For a Clifford element
$y$ of parity $\eta$ and $x\in D$ put
\[
                 \partial_x(y)=xy-(-1)^\eta yx .
\]
By \eqref{cl:left} and \eqref{cl:right}, applying $\partial_x$
to the Clifford coefficient costs one fresh exterior axis: use
the same axis for the two operations and subtract the corresponding
multiple of the second law. For $I=\{i_1<\cdots<i_t\}$ the
Clifford relation gives
\[
 \partial_x(z_I)=\sum_{a=1}^t(-1)^{a-1}
            \langle x,z_{i_a}\rangle\,z_{I\setminus\{i_a\}} .
\]
Indeed, commute $x$ from the left through the $t$ factors. The
last term cancels the right product in $\partial_x$.

For each $j\in J$, in increasing order, take
$x=z_j/\langle z_j,z_j\rangle$ and apply $\partial_x$ on a
fresh axis. The current Clifford parity changes at each step.
These operations kill $z_I$ unless $J\subseteq I$. By maximal
cardinality the only surviving monomial is $z_J$, and its indices
are removed from left to right, with coefficient one at each
removal. This includes $J=\varnothing$, when $z$ is already
a scalar. Rescale the resulting nonzero scalar and use
\eqref{cl:left} once more with $c_{12}$. We obtain $A'c_{12}$
at total profile zero alone. The exterior factor $A'$ is a
nonzero wedge, and its degree is even since $\deg A+|J|$ is odd.
Writing $\deg A'=2b$, we have
\[
  2b=\deg A+|J|+1\le r+2r(p-1)+(p-2)+1=(2p-1)r+p-1 .
\]
Renumber the axes, correcting the overall sign if necessary.
The coefficient is exactly that of
\[
           [[u_1,h_1,\ldots,h_b],u_2,\ldots,u_p],
           \qquad h_j=[x_{2j-1},x_{2j}],
\]
with independent private inputs. Each central actor difference
supplies its simple bivector, and the bracket has weight
$c_{12}$. Lemma~\ref{cl:criterion} identifies these words in
$\mathcal B_p$, and hence the displayed word is a law of
$\mathcal W$. Since $\mathcal W\subseteq\mathcal A_p$,
Theorem~\ref{pg:cutoff} gives the Specht assertion of
Theorem~\ref{cl:main}.

\subsection{Comparison with the Gupta--Krasilnikov variety}

We recall the defining laws of $\mathcal H_p$ from
\cite[Section~4.2, Theorem~6]{GK03}. Put $t=[x_1,x_2,x_3]$ and
$u_j=\prod_{i=1}^j[x_{2i+2},x_{2i+3}]$, with the factors in increasing
order. In addition to $x^{p^2}=1$, the laws are
\[
 [t_1,\ldots,t_{p+1}]=1,\qquad
 [t,t^{u_j},\ldots,t^{u_j^{p-1}}]=1\quad(j\ge1),
\]
where the $t_i$ are triple commutators on disjoint sets of variables.

\begin{proposition}\label{prop:gk}
For every odd prime $p$, $\mathcal B_p\subsetneq\mathcal H_p$.
\end{proposition}
\begin{proof}
It suffices for inclusion to check the laws in each $O_{p,n}$.
The exponent is $p^2$ by Theorem~\ref{cl:main}. Every triple
commutator lies in the base group $B$, since the acting group has
class at most two. A bracket of $p+1$ base elements is trivial by
the length filtration. This gives the first commutator law.

Fix $j\ge1$ and an evaluation of the second law in $O_{p,n}$.
Choose a lift to $B^*$ of the value of $t$, and let $v$ be its
degree-one part. Since $u_j$ is a product of commutators, its image
in the acting group belongs to $0\oplus\Lambda^2V$. Write this image
as $(0,d)$. Conjugation by a base element acts trivially in degree
one. Thus in the $i$th conjugate $t^{u_j^i}$ each basis entry
of $v$ indexed by $(a,c)$ is translated to $(a,c+id)$, for
$0\le i<p$. In a bracket of length $p$, only the degree-one part of
each entry contributes, and the degree-$p$ term is their Lie bracket.
Expand it multilinearly. Terms with a repeated colour vanish. For
the others, formula~\eqref{cl:lie} depends only on the profiles and
the sum of the central coordinates. The translations leave each profile fixed. They add
$\binom{p}{2}d$ to the sum of the central coordinates, which leaves
this sum unchanged since $p$ is odd and $d\in\Lambda^2 V$.
Thus each term has the same value under $\Phi$ as the corresponding
term without translations. Their sum is
$\Phi([v,\ldots,v])=0$. The
degree-$p$ term belongs to $N_P$, so the group commutator is trivial
in $O_{p,n}$.

To see that the inclusion is strict, observe that $[x,y,z]^p=1$
holds in $\mathcal B_p$, since the base of each $O_{p,n}$ has
exponent $p$. On the other hand, every group of class at most three
and exponent dividing $p^2$ belongs to $\mathcal H_p$, since its
triple commutators are central. We construct one in which a triple
commutator has order $p^2$.

Write $q=p^2$ and let $U$ be the group of upper unitriangular
$4\times4$ matrices over $\mathbb Z/q\mathbb Z$. Let $H\le U\times U$
consist of the pairs whose first superdiagonals are $(a,b,c)$ and
$(a,c,b)$, respectively. These triples add under multiplication, so
the condition defines a subgroup. With $E_{ij}$ denoting the matrix
units, put $z(s)=1+sE_{14}$ and
$D=\{(z(s),z(s)):s\in\mathbb Z/q\mathbb Z\}$. This subgroup is
central, and $H/D$ has class at most three because $U$ does.
For $1+M\in U$ with first superdiagonal $(a,b,c)$, we have $M^4=0$
and $M^3=abcE_{14}$. Since $q$ is odd, $q$ divides $\binom q2$, so
\[
 (1+M)^q=z\bigl(\tbinom q3 abc\bigr).
\]
Interchanging $b$ and $c$ leaves this power unchanged. Thus every
$q$th power in $H$ lies in $D$, including when $p=3$.

Finally, put $e_{ij}=1+E_{ij}$. The three elements
$(e_{12},e_{12})$, $(e_{23},e_{34})$, $(e_{34},e_{23})$ of $H$
have left-normed commutator $(z(1),1)$. In the first coordinate
$[e_{12},e_{23}]=e_{13}$ and $[e_{13},e_{34}]=z(1)$, while in the
second $[e_{12},e_{34}]=1$. Its image in $H/D$ has order $q$,
since $(z(s),1)\in D$ only for $s=0$. Hence $H/D$ distinguishes
the two varieties.
\end{proof}

\section{An exterior invariant of labelled coefficients}
\label{la:section}

The tests in Section~\ref{cl:section} use the quotient
$D=P_0/\mathbb F_p\theta$, where $\theta=(1,\ldots,1)$. In this quotient
two slot vectors have the same image precisely when their difference
is a multiple of $\theta$. To distinguish laws that satisfy all those tests, we
work in $P_0$ before passing to $D$. Theorem~\ref{la:nat} describes
how the resulting invariant behaves under a word substitution.

Write $U=\mathbb F_p^r$ with basis $e_1,\ldots,e_r$ and let
$x_i=(e_i,0)\in S(U)$. We use juxtaposition for exterior
multiplication and the unit $X(c)$ of Section~\ref{intro:section}.

\subsection{Keeping the radical of the slot space}

Let $P=\mathbb F_p^p$ have the standard dot product and basis $f_1,\ldots,f_p$.
Write $\theta=\sum_j f_j$, $P_0=\theta^\perp$ and $D=P_0/\mathbb F_p\theta$.
Form the Clifford algebras
\[
 \widehat L=\operatorname{Cl}(P),\qquad
 L_0=\operatorname{Cl}(P_0),\qquad L=\operatorname{Cl}(D)
\]
with relations $ab+ba=\langle a,b\rangle 1$ on vectors.
All tensor products of exterior and Clifford algebras here are ordinary
tensor products, so elements of the two factors commute. Parity in
the tensor product is the sum of parities modulo two.

Identify the vector space of $\widehat L$ with $\Lambda P$ by letting
each vector act by exterior multiplication plus one half of contraction
and applying a Clifford element to $1$. We call the resulting exterior
element its symbol. This is an isomorphism since the ordered products
on the standard basis map to the corresponding basis wedges.
For any subspace of $P$ the same assertion on a basis of the subspace
follows by triangularity in exterior degree. In particular $L_0$
embeds in $\widehat L$ with symbol space $\Lambda P_0$.
Write $\operatorname{sc}$ for the degree-zero part of the symbol, also
extended over $\Lambda U$. On $L_0$ right multiplication by $\theta$
appends $\theta$ to the symbol by exterior multiplication on the right.
This follows from $\theta\perp P_0$ by applying the operators of a
Clifford monomial to $\theta$. Consequently
\begin{equation}\label{la:rad}
 \ker(L_0\longrightarrow L)=L_0\theta
       =\ker(Z\mapsto Z\theta\text{ on }L_0),\qquad
 \operatorname{sc}(Z\theta)=0,\qquad
 \operatorname{sc}(f_j Z\theta)=\tfrac12\operatorname{sc}(Z).
\end{equation}
For the last identity only the degree-one part of the symbol of
$Z\theta$ can contribute.

For $v=\sum_j v_j f_j\in U\otimes P$ put
$R(v)=\prod_j(1+v_j f_j)$ in $\Lambda U\otimes\widehat L$.
The factors commute. Combining equal indices gives
\begin{equation}\label{la:mult}
 R(v)R(w)=X\big(\tfrac12\sum_j v_j w_j\big)R(v+w).
\end{equation}
In particular $R(-v)=R(v)^{-1}$. The symbol in Clifford degree $h$
has as its coefficients the minors of order $h$ of $v$, by expansion
of the product. Thus if $v\in U\otimes P_0$ the symbol is in
$\Lambda U\otimes\Lambda P_0$ and the degree-$p$ term is zero.
In this case $R(v)=\sum_{h=0}^{p-1}v^h/h!$, as is seen by expanding
the powers in the standard basis. Its image in $L$ is the lift $R$
of the corresponding tensor in $U\otimes D$.

For each $s\in U$ set
\[
 C_s=R(sf_p)(\Lambda U\otimes L_0),\qquad K_s=C_s\theta,
 \qquad C(U)=\bigoplus_s C_s,\qquad K(U)=\bigoplus_s K_s .
\]
Here $sf_p$ stands for $s\otimes f_p$. The index $p$ can be replaced
by any other slot, by \eqref{la:mult}. The symmetric group
$\mathfrak S_p$ acts by permuting the $f_j$ and fixes $\theta$.
An actor $h=(a,c)$ acts in slot $j$ by an operator $U_j(h)$ taking
$A\in C_s$ to $X(c)R(af_j)A$ at $s+a$. Indeed the new tensor of
profiles has sum $s+a$, so \eqref{la:mult} puts the result in
$C_{s+a}$. These are left actions, they commute across different
slots and they preserve $K(U)$. Extend them linearly over the actor
group ring.

Let $M(U)$ be the direct sum of copies of $C(U)$ indexed by ordered
label tuples $\boldsymbol i=(i_1,\ldots,i_p)$ with $1\le i_j\le r$.
Write $\boldsymbol i A$ for an entry in one copy, and let permutations
move labels along with slots. Write $M_K(U)$ for the corresponding
sum of copies of $K(U)$. We use coinvariants, the quotient by the
linear span of all $\sigma z-z$. On $M(U)_{\mathfrak S_p}$ let $N$
be the norm with values in $M(U)$, given by summing over all
permutations. The sum is defined without division by $p!$. Define the equivariant map $E\colon M(U)\to C(U)$ by
\begin{equation}\label{la:E}
 E(\boldsymbol i A)=\prod_{j=1}^p (U_j(x_{i_j})-1)A .
\end{equation}
The scalar part $\operatorname{sc}(Ey)$ at each profile is well defined
on coinvariants. The first component of a pair below retains
the generator labels. The second records a correction after the
labels have been removed. Section~\ref{sl:section} associates to each law a pair satisfying
the two conditions in the following definition. Put
\begin{equation}\label{la:H}
\begin{split}
 H(U)=\{(y,e)\in (M(U)_{\mathfrak S_p}\oplus
                    K(U)_{\mathfrak S_p})_{\mathrm{odd}}:\qquad\\
                 Ny\in M_K(U),\quad \operatorname{sc}(Ey+e)=0\}.
\end{split}
\end{equation}

\subsection{Two types of label tuples}

Call a tuple diagonal if all labels agree and mixed otherwise.
A mixed tuple has stabilizer of order prime to $p$, since its
order is a product of factorials of multiplicities less than $p$.
Fix one tuple in such an orbit. Transporting entries to it and
averaging there over its stabilizer represents any coinvariant
on that orbit uniquely by a stabilizer-invariant element at the
chosen tuple. Its norm at that tuple is the order of the stabilizer
times this element. Thus the mixed part of $y$ satisfying
$Ny\in M_K(U)$ has representatives in $M_K(U)$.

\begin{lemma}\label{la:diag}
 On a diagonal tuple at $s$, the coinvariants of $C_s$ identify with
 $\Lambda U$ by $\operatorname{sc}$. An element with scalar part $b$
 has representative $R(sf_p)b$. Its norm belongs to $K_s$.
\end{lemma}
\begin{proof}
At $s=0$, the symbol identifies the Clifford coinvariants with those
of $\Lambda P_0$. The subgroup fixing $p$ permutes the basis
$f_j-f_p$ for $j<p$. In degrees at least two every basis wedge changes
sign under some transposition of its indices, hence has zero class.
In degree one each $f_j-f_p$ changes sign under $(j\ p)$.
This leaves just the scalars. At general $s$, transport the action
to $\Lambda U\otimes L_0$ by multiplying on the left by $R(-sf_p)$.
A permutation $\sigma$ now acts by its usual action followed by
left multiplication by $1+s(f_{\sigma(p)}-f_p)$. Modulo terms of
higher exterior degree in $U$ this is the action at zero. Starting in
the lowest degree and treating successively the finitely many degrees,
one eliminates all nonscalar Clifford symbols using the permutation
differences just described. This gives a representative $R(sf_p)b$.
Its scalar is $b$, and the original scalar map is permutation
invariant, proving uniqueness. The norm of this representative is
$(p-1)!\,s\theta b$, which lies in $K_s$ since
$R(sf_p)s\theta=s\theta$.
\end{proof}

For $A=R(sf_p)Z\theta\in K_s$ put
\[
 q_s(A)=\operatorname{sc}(Z)\pmod{s\Lambda U}.
\]
The value is independent of $Z$ by \eqref{la:rad}. It is also
independent of the normalizing slot since changing that slot multiplies
$Z$ on the left by a unit congruent to one modulo $s$. In particular
$q_s$ is permutation invariant. We have
\begin{equation}\label{la:q}
 2\operatorname{sc}(A)=s q_s(A)
\end{equation}
in $\Lambda U$, where multiplication by $s$ is well defined on
the displayed quotient.

For the moment assume just the parity and norm conditions in
\eqref{la:H}. Take a mixed representative
$y_{\rm m}\in M_K(U)$ by the orbit procedure above. Use
$R(uf_p)b_{i,u}$ as diagonal representative at label $i$ and
profile $u$, with $b_{i,u}$ odd. Define
\begin{equation}\label{la:lambda}
 \lambda_s(y,e)=q_s\big((Ey_{\rm m}+e)_s\big)
       -\sum_{i=1}^r\sum_{t\in \mathbb F_p} e_i b_{i,s-t e_i}
       \quad\text{in }\Lambda^{\rm even}(U/\mathbb F_p s).
\end{equation}
We use the identification $\Lambda(U/\mathbb F_p s)=\Lambda U/(s\Lambda U)$.
The mixed term is unchanged under transport and stabilizer averaging,
by equivariance of $E$ and invariance of $q_s$. Indeed, on a mixed orbit the transport and averaging map
identifies coinvariants with stabilizer invariants in the chosen
copy. It restricts to the same identification for the radical
subspace. Hence two mixed representatives in $M_K(U)$ with
the same ambient class have the same class in the radical
coinvariants. The second
coordinate $e$ is taken in the coinvariants of $K(U)$ itself.
In fact write $G=\mathfrak S_p$. At each profile the map
induced by inclusion is described by
\begin{equation}\label{la:inclusion}
 \begin{aligned}
  (K_s)_G&\longrightarrow (C_s)_G,\\[-2pt]
  \Lambda U/(s\Lambda U)&\longrightarrow\Lambda U,
  & [b]&\longmapsto\tfrac12 s\wedge b ,
 \end{aligned}
\end{equation}
where the identifications are by $q_s$ and $\operatorname{sc}$,
respectively. To verify the first identification, observe that
right multiplication by $\theta$ maps $C_s$ onto $K_s$
equivariantly with kernel $K_s$, by \eqref{la:rad}. Hence
$(K_s)_G$ is the quotient of $(C_s)_G$ by the image of $K_s$:
if $x\theta=\sum_i(\sigma_i z_i-z_i)$ with $z_i\in K_s$,
choose $x_i\in C_s$ such that $x_i\theta=z_i$. Then
$x-\sum_i(\sigma_i x_i-x_i)$ belongs to $K_s$ and represents
the class of $x$ in $(C_s)_G$. Conversely every element of
$K_s$ is killed by right multiplication by $\theta$. By
Lemma~\ref{la:diag} the latter coinvariants are $\Lambda U$.
The image of $K_s$ there is exactly $s\Lambda U$, by
\eqref{la:q} and $q_s(R(sf_p)b\theta)=[b]$ for arbitrary $b$.
Since $R(sf_p)b$ represents the scalar $b$, the resulting
quotient identification is $q_s$. Equation~\eqref{la:q} now
gives the arrow in \eqref{la:inclusion}.

If $s\ne0$, choose a basis of $U$ beginning with $s$. The kernel of
exterior multiplication by $s$ is then $s\Lambda U$, so the induced
map in \eqref{la:inclusion} is injective. At $s=0$ the map is zero.
For example, $\theta$ has zero ambient class although $q_0(\theta)=1$.
It is therefore necessary to keep the class of $e_0$ in $(K_0)_G$
when computing $q_0(e_0)$.
We abbreviate $\lambda_s(y,0)$ to $\lambda_s(y)$.

\begin{lemma}\label{la:zero}
 If $(y,e)\in H(U)$, then $\lambda_s(y,e)=0$ for $s\ne0$.
 For any odd $z\in M_K(U)$, including entries with diagonal labels,
 \[
 \lambda_0(z)=q_0\big((Ez)_0\big).
 \]
 Here and below a representative in the argument of $\lambda$ denotes
 its coinvariant class. In particular $(y+z,e-Ez)$ belongs to
 $H(U)$ whenever $(y,e)$ does, and
 $\lambda_0(y+z,e-Ez)=\lambda_0(y,e)$.
\end{lemma}
\begin{proof}
Take one diagonal term $R(uf_p)b$ with label $i$ and put $a=e_i$.
In \eqref{la:E} a subset $J$ of slots contributes with sign
$(-1)^{p-|J|}$ at $s=u+|J|a$. Its unsigned scalar is
$(1+\mathbf1_{p\in J}au/2)b$, by \eqref{la:mult}.
For a fixed size $j$ with $0<j<p$, the constant contributions
sum to zero and the signed count of subsets containing $p$ is
$(-1)^{p-j}\binom{p-1}{j-1}=1$ in $\mathbb F_p$. The empty and full
subsets together give $au b/2$ at $u$. Thus at every $s=u+t a$
the scalar is $au b/2=-s a b/2$. By \eqref{la:q} this proves
$2\operatorname{sc}((Ey+e)_s)=s\lambda_s(y,e)$. For $s\ne0$ the
kernel of multiplication by $s$ on $\Lambda U$ equals $s\Lambda U$,
as is seen in a basis starting with $s$. This proves the first claim.

For the second claim only diagonal terms require proof. For
$R(uf_p)Z\theta$ with label $i$ both sides are zero unless $u$ is
a multiple of $a$. In that case the diagonal contribution in
\eqref{la:lambda} is zero by \eqref{la:q}. For the other side
keep only subsets with $u+|J|a=0$. Before the final $Z\theta$
their factors are $1+uf_p+a\sum_{j\in J} f_j$ since $au=0$.
The signed sum is $a\theta$, by the same subset counts.
Thus the sum including $Z\theta$ vanishes, since $\theta Z\theta=0$
for $Z\in\Lambda U\otimes L_0$.
\end{proof}

\subsection{Ordinary word substitutions}

Consider substituting words $G_i$ in generators $x'_l$ for $x_i$.
Denote the target vector space by $W$, its basis by $e'_l$, and the
actor substitution by $\psi=(g,\mu)$, so
\[
 \psi(a,c)=(ga,(\Lambda^2 g)c+\mu(a)).
\]
Here $g\colon U\to W$ and $\mu\colon U\to\Lambda^2 W$ are linear.
On $C(U)$ send $A$ at $s$ to
$X(\mu(s))(\Lambda g\otimes 1)A$ at $gs$, adding entries whose
profiles coincide. This map $\psi_*$ commutes with permutations,
respects $K$ and intertwines $U_j(h)$ with $U_j(\psi h)$.

Write $w_l(G)$ for the right Fox derivatives, defined by
$w_l(x'_m)=\delta_{lm}$, $w_l(GH)=w_l(G)H+w_l(H)$ and
$w_l(G^{-1})=-w_l(G)G^{-1}$. These rules respect cancellation and
give, by induction,
\begin{equation}\label{la:fox}
 \sum_l (x'_l-1)w_l(G)=G-1 .
\end{equation}
We use the same notation for the images in the integral actor group
ring or in its reduction over $\mathbb F_p$. On labelled coefficients put
\begin{equation}\label{la:sub}
 \psi_*(\boldsymbol i A)=
 \sum_{\boldsymbol l}\boldsymbol l
       \left(\prod_{j=1}^p U_j(w_{l_j}(G_{i_j}))\right)\psi_* A .
\end{equation}
The map again commutes with permutations and carries $M_K(U)$ into
$M_K(W)$. Formula \eqref{la:fox} gives $E\psi_*=\psi_*E$. In
particular the substitution preserves both conditions
in \eqref{la:H}.

\begin{theorem}\label{la:nat}
 For $(y,e)\in H(U)$ and any ordinary word substitution,
 \[
 \lambda_0(\psi_*y,\psi_*e)=(\Lambda g)\lambda_0(y,e).
 \]
\end{theorem}
\begin{proof}
A substitution with linear part $g$ sends precisely the profiles
$s\in\ker g$ to zero. We first keep all their contributions,
assuming only the norm condition on $y$. This gives
\begin{equation}\label{la:full}
 \lambda_0(\psi_*y,\psi_*e)=
      \sum_{s\in\ker g}X(\mu(s))(\Lambda g)\lambda_s(y,e).
\end{equation}
For $gs=0$ we write $\Lambda g$ also for the map from
$\Lambda(U/\mathbb F_p s)$ induced by $g$. Lemma~\ref{la:zero} will then
give the theorem.

For $e$ the formula follows from the definition of $q_s$ because
$R(sf_p)$ maps to $1$ when $gs=0$. For a mixed representative in
$M_K(U)$ use the second part of Lemma~\ref{la:zero} at the target
and commute $E$ with substitution. This reduces the mixed
contribution to the same calculation as for $e$, even on labels
that become diagonal.

It remains to consider a diagonal term $R(sf_p)b$ at label $i$,
with $e=0$. Set
\[
 u=gs,\qquad b'=X(\mu(s))(\Lambda g)b,\qquad
 (a,c)=(ge_i,\mu(e_i)).
\]
The right side of \eqref{la:full} on this term is
\begin{equation}\label{la:desired}
 -\sum_{t\in \mathbb F_p}\mathbf1_{u+ta=0} X(tc) a b'.
\end{equation}
Write $w_l(G_i)=\sum_h n_{lh}h$ in the integral actor group ring.
A choice $F=(l,h)$ has coefficient $n_F=n_{lh}$.
Expansion in \eqref{la:sub} assigns one choice to each slot.
Separate the tuples of choices into permutation orbits.

First, repeating a single choice $F=(l,(v,d))$ yields, with
weight $n_F^p$, the diagonal coefficient
$R(v\theta)R(uf_p)b'$ at $u$. Its scalar is $(1+vu/2)b'$ by
\eqref{la:mult}. In \eqref{la:lambda} the term involving $vu$ cannot
contribute, since $u$ must be a multiple of $e'_l$. The total for
these constant choices is therefore
\begin{equation}\label{la:constant}
 -\sum_{F=(l,h)}n_F^p\sum_{t\in \mathbb F_p}
          \mathbf1_{u+t e'_l=0}\,e'_l b'.
\end{equation}

Now take a nonconstant orbit $\mathcal O$ with representative
$(F_1,\ldots,F_p)$ and stabilizer $J$. Write $T$ for the operator
which applies the prescribed shifts and inserts those labels.
The integer $|J|$ is prime to $p$. In coinvariants we can apply the
inverse permutation to each permuted tuple of choices, averaging
over $J$ to count each tuple once. With the common weight
$\prod_j n_{F_j}$ suppressed this gives
\[
 \frac1{|J|}\sum_{\sigma\in\mathfrak S_p}
        T R(uf_{\sigma^{-1}(p)})b'
       = \frac{(p-1)!}{|J|}\,T(u\theta b').
\]
The factor is the reduction of the integer $|\mathcal O|/p$.
Since $u\theta b'=R(uf_p)u b'\theta$, this representative is
in $M_K(W)$ even if all target labels agree. By
Lemma~\ref{la:zero} its contribution is obtained by applying
$E$ and then $q_0$.

In slot $j$ with choice $(l,h)$, the operator $E$ gives the
difference between shifts by $x'_l h$ and $h$. Take endpoints
$(v_j,d_j)$ from these differences. Before their signs, the
result of applying $q_0$ is
\begin{equation}\label{la:end}
 \mathbf1_{\sum_j v_j=-u}\,X\Big(\sum_j d_j\Big) u b'.
\end{equation}
Indeed the Clifford product before the final $\theta$ is
$R(\sum_j v_j f_j)R(uf_p)$, multiplied by $u b'$ and the exponential
of the offsets. On the indicated support its combined profile tensor
has sum zero. Its scalar factor $1+v_p u/2$ from
\eqref{la:mult} acts trivially on $u b'$.

Expression \eqref{la:end} is symmetric. To account for
$|\mathcal O|/p$, temporarily use the integral group ring of the
\emph{additive} group $W\oplus\Lambda^2 W$, with basis $[v,d]$.
For $F=(l,h)$ set $d_F=[x'_l h]-[h]$, computing $x'_l h$ in
$S(W)$ before relabelling its coordinates. Thus
$\sum_F n_F d_F=[a,c]-[0,0]$ by \eqref{la:fox}. From now on
multiplication adds coordinate pairs. The nonconstant contribution
is the image of
\begin{equation}\label{la:integral}
 \frac{([a,c]-[0,0])^p-\sum_F n_F^p d_F^p}{p}
\end{equation}
by the additive map $[v,d]\mapsto\mathbf1_{v=-u}X(d)u b'$.
Indeed the omitted terms are precisely the constant choices,
and the remaining orbit sizes are divisible by $p$.
Each individual power of a difference is also divisible by $p$.
In the additive group of exponent $p$ the two pure powers cancel,
and after integral division we have
\[
 \frac{([A]-[B])^p}{p}
 \equiv \sum_{t\in \mathbb F_p^\times}t^{-1}[t(A-B)]\pmod p.
\]
In fact the term choosing $[A]$ exactly $t$ times has index
$tA+(p-t)B=t(A-B)$. For $1\le t<p$ its integer coefficient
after division is $(-1)^{p-t}\binom{p}{t}/p$. Modulo $p$ this
is $(-1)^{p-t}\binom{p-1}{t-1}/t=1/t$.

The first power in \eqref{la:integral} therefore yields the terms
$t\ne0$ of \eqref{la:desired}, since on their support $u/t=-a$.
For $h=(v,d)$ the displacement of $d_F$ is
$(e'_l,e'_l v/2)$. On its support $u/t=-e'_l$ and
$X(t e'_l v/2)$ acts trivially on $u b'$. The subtracted powers
therefore cancel the terms $t\ne0$ of \eqref{la:constant}.
Finally $\sum_{F=(l,h)}n_F^p e'_l=a$ in $W$, by the exponent sums
of $G_i$. This gives precisely the term $t=0$ of
\eqref{la:desired}, finishing the proof.
\end{proof}

\section{From group identities to exterior coefficients}
\label{sl:section}

To apply the invariant of Section~\ref{la:section} to a group law
$w$, we construct a pair $(y(w),e(w))$ satisfying \eqref{la:H}.
The entry $y(w)$ comes from the terms of tensor length $p$, with
central shifts represented by exterior units. Shorter terms can
also reach length $p$ under substitution. They give the correction
$e(w)$ and require us to retain the original shifts until after
substitution. Throughout this section tensor length counts base
letters, independently of exterior degree.

Write $G=\mathfrak S_p$ and $\mathcal E_U=\Lambda^{\rm even}U$.
Over $\mathcal E_U$ form the free associative algebra on letters
$t_{i,a}$ indexed by input labels $i$ and profiles $a\in U$.
For $h=(a,c)\in S(U)$ put
\[
                 \tau_{i,h}=X(c)t_{i,a}.
\]
There is a right actor action by $\mathcal E_U$-algebra
automorphisms with $\tau_{i,h}^{h'}=\tau_{i,hh'}$.
In computations with units discard lengths greater than $p$.
Use the two polynomials
\[
  \operatorname{ex}(A)=\sum_{0\le j<p} A^j/j!,\qquad
  \operatorname{lo}(1+A)=\sum_{1\le j<p}(-1)^{j-1} A^j/j
\]
for $A$ of positive length. They are inverse through length $p-1$,
and $\operatorname{ex}(-A)=\operatorname{ex}(A)^{-1}$ through
length $p$, by cancellation in opposite pairs in that last length.

Let $w$ be a law of $\mathcal B_p$ on $r$ variables. Its free actor
is one. Collecting actors to the left in $w(x_i B_i)$ gives an
ordered list of $ (B_i^{h})^{\epsilon}$ with $\epsilon=\pm1$.
For $h=(a,c)$ let $n_{i,a,c}$ be the signed integer count in this
list and $n_{i,a}=\sum_c n_{i,a,c}$. We use
\begin{equation}\label{sl:rows}
 \sum_c n_{i,a,c}X(c)=0,\qquad
             \sum_a n_{i,a}=0\pmod {p^2}.
\end{equation}
Indeed, keep one label and give it an elementary base input of
one colour at identity index in a coloured test group. The
length-one quotient records $\sum_c n_{i,a,c}X(c)$ at each
profile, with $U$ embedded in a sufficiently large odd dimension.
This is the singleton test in the construction of $O_{p,n}$.
For the second assertion set all other inputs equal to one
and take an element of order $p^2$ at label $i$. The remaining
exponent sum is exactly $\sum_a n_{i,a}$.

\subsection{Primitive coefficients}

Free Lie algebras and primitive elements are treated
systematically in Reutenauer \cite{Reutenauer}. In
characteristic $p$ a primitive element of tensor length
$p$ can have a pure $p$th-power part. The next lemma
separates that part explicitly, including its coefficient.
This is why the calculation cannot use only the usual
logarithm through length $p-1$.

In the suffix list take $B_i=\operatorname{ex}(t_{i,0})$ and
denote the product by $D_w$. Thus its factors are
$\operatorname{ex}(\epsilon\tau_{i,h})$.
\begin{lemma}\label{sl:primitive}
Every component of $\operatorname{lo}(D_w)$ of length less than $p$
is a Lie polynomial and its linear part is zero. In length $p$ it is
\[
                 Y_w+\sum_{i,a}(n_{i,a}/p)t_{i,a}^p ,
\]
where $Y_w$ is a Lie polynomial. The integers in the coefficients
are divided before reduction modulo $p$.
\end{lemma}
\begin{proof}
Use the coproduct $\Delta t=t\otimes1+1\otimes t$ on the free
letters over $\mathcal E_U$, truncating by total length on tensor products. Each
factor of $D_w$ is group-like through length $p-1$. The failure
of the group-like equality in length $p$ for a factor on
$t=t_{i,a}$ is, up to sign,
\[
  \epsilon X(c)^p \sum_{j=1}^{p-1}
              t^j\otimes t^{p-j}/(j!(p-j)!).
\]
These errors add in the product. They cancel since $X(c)^p=1$
and $n_{i,a}=0\bmod p$ by \eqref{sl:rows}. The same equation
makes the linear part zero. Hence the logarithm is primitive through
length $p$. Indeed, on $(D_w\otimes1)(1\otimes D_w)$ its two
arguments commute and start, after removal of their constants,
in length at least two. The usual additive logarithm formula
therefore needs only denominators prime to $p$.

For completeness, a multihomogeneous primitive polynomial in which
a letter $t$ occurs $m$ times, $0<m<p$, is a Lie polynomial.
Let $\partial$ be the derivation counting $t$, and let $S_0$
reverse monomials with sign $(-1)^{\rm length}$. The map
$A\mapsto\sum S_0(A_{(1)})\partial(A_{(2)})$ with
$\Delta A=\sum A_{(1)}\otimes A_{(2)}$ acts on the primitive
polynomial by $m$. On a nonempty monomial it takes the left-normed
bracket of the letters with $\partial$ applied to the first.
This follows by appending one letter and using
$\sum S_0(A_{(1)})A_{(2)}=0$ on nonempty monomials, itself immediate
by induction. Divide by $m$. This leaves only the pure $p$th powers
to consider.

Keep only $t_{i,a}$ in $D_w$. The positive lengths below $p$
vanish by \eqref{sl:rows}, so the logarithm has the same top
coefficient as the product. Lift $c$ on the chosen basis to an
integral bivector $\widetilde c$, and use the product of elementary
exterior factors to lift $X(c)$ to $\widetilde X(c)$. Calculate first in the exterior
algebra over $\mathbb Z_{(p)}$, the rationals whose denominators
are prime to $p$. To obtain the numerator below, multiply the
degree-$p$ coefficient by $p!$. From the full multinomial sum
remove the terms taking all $p$ letters from one factor, since
the exponential stops at $p-1$. For an inverse factor the
removed term has negative sign because $p$ is odd. The
coefficient is therefore the reduction of
\[
 \frac{(\sum_c n_{i,a,c}\widetilde X(c))^p
                -\sum_c n_{i,a,c}\widetilde X(c)^p}{p!}.
\]
The first power is divisible by $p^p$. The second sum is
$n_{i,a}$ modulo $p^2$, since $\widetilde X(c)^p=1+p\widetilde c$
modulo $p^2$ and \eqref{sl:rows} gives $\sum_c n_{i,a,c} c=0$.
Cancel $p$ from numerator and denominator before reduction.
Pairing each nonzero residue with its inverse leaves only
$1$ and $-1$ unpaired, so $(p-1)!=-1$ in $\mathbb F_p$.
The coefficient is consequently $n_{i,a}/p$ modulo $p$. A Lie polynomial
of length $p$ contains no monomial $t^p$, so its separation
from the powers is unique.
\end{proof}

\subsection{From Lie polynomials to labelled coefficients}

Define $\beta$ on Lie polynomials of length $p$ as follows.
On a left-normed bracket of $p$ letters $\tau_{i_j,h_j}$, with
$h_j=(v_j,d_j)$, it takes the class in $M(U)_G$ of
\begin{equation}\label{sl:beta}
   (i_1,\ldots,i_p)X\big(\textstyle\sum_j d_j\big)
                      R\big(\textstyle\sum_j v_j f_j\big)(f_1-f_2)
          \quad\text{at } s=\sum_j v_j.
\end{equation}
Extend linearly over $\mathcal E_U$.
To check well-definedness, first use the larger module with full
$\Lambda U\otimes\widehat L$ at every profile. On an associative
monomial use the same formula with final weight $f_1$. Upon
reordering slots in coinvariants the weight records the first
letter of each term. Thus a left-normed bracket gives
\eqref{sl:beta}, and a bracket of two factors both of Lie length
at least two has zero image. Indeed the coefficients of either
such factor sum to zero when the letters commute.
The inclusion of $M(U)$ into the larger module is injective on
coinvariants. On a mixed orbit use stabilizer averaging in both
modules. On a diagonal orbit the scalar map on the larger
module is permutation invariant, and its restriction detects
the entire class by Lemma~\ref{la:diag}. Thus the class in $M(U)_G$ is determined by its image in the
larger module, for any finite set of labels. The map from the
coinvariants of the radical to $M(U)_G$ requires separate
consideration below. Set $y(w)=\beta(Y_w)$.
For a single label we omit the label and use the target $C(U)_G$.

\begin{lemma}\label{sl:jacobson}
For a linear combination $A=\sum_t a_t t$ of the free letters over
$\mathcal E_U$, put $J(A)=A^p-\sum_t a_t^p t^p$. It is a Lie
polynomial. The class $\beta(J(A))$ is unchanged on replacing
$A$ by $A^h$ for a common right translation $h\in S(U)$.
\end{lemma}
\begin{proof}
Primitivity and the multidegree argument of
Lemma~\ref{sl:primitive} give the first assertion. Fix a multiset
of $p$ letters with multiplicities $m_t<p$ and choose a slot order
for it. In the associative computation of $\beta$, sum over all
$p!$ orders of the numbered occurrences, then divide by
$\prod_t m_t!$. Each possible first position occurs $(p-1)!$
times. Thus its contribution is represented in the chosen
order by the atom with last factor
\[
     \frac{(p-1)!}{\prod_t m_t!}\big(\textstyle\prod_t a_t^{m_t}\big)
                    \theta .
\]
Here the atom has the profiles of the ordered letters and zero
offsets. Translation permutes the free letters up to unit factors,
so the same computation applies to their translates. For $h=(b,d)$
the total profile is unchanged and the new product before $\theta$
is the old product times $R(b\theta)=1+b\theta$ on the right,
by \eqref{la:mult} and $pd=0$. Since $\theta^2=0$, the result
is unchanged. The pure multisets are absent in $J(A)$.
\end{proof}

\subsection{Substituting homogeneous blocks}\label{subsec:blocks}

A central shift $(0,c)$ multiplies a single collapsed letter
by $X(c)$. Applied to a product of two letters it multiplies
both, giving $X(c)^2=X(2c)$. Thus, to substitute a block of
letters for one input, we keep its shift until the block length
is known. The mixed terms obtained this way give the correction
$e(w)$. We keep their positions numbered until
Lemma~\ref{lem:blocktest} places the whole multilinear
expression in the radical space.

Initially use the free letters $A_i^h$ with actor indices,
without collapsing the central offsets. For a word $w$ write its
value on $x_i\exp(A_i)$ with the actors
moved to the left. The resulting base expression is a product of
signed exponentials of shifted letters $A_i^h$, $h\in S(U)$.
Through degree $p-1$ its logarithm is a Lie series, with coefficients
in $\mathbb F_p$. Indeed the usual exponential and logarithm through this degree
have denominators prime to $p$. The Lie assertion also follows by
taking the coproduct with primitive letters. The logarithm is
primitive in each of these degrees, and on primitive tensors of
degree $j$ the map sending a word to its left-normed bracket acts
by multiplication by $j$: sum the counting derivations
in the proof of Lemma~\ref{sl:primitive} over the letters.
In particular, with two formal letters $A,B$ this proves that
$\operatorname{lo}(\operatorname{ex}(A)\operatorname{ex}(B))$
is a Lie series in degrees less than $p$. Substitution of
positive-degree expressions gives the truncated
Baker--Campbell--Hausdorff formula used below. When both
expressions start in degree two, formal degrees above
$\lfloor p/2\rfloor$ cannot contribute through degree $p$.
This also justifies the use of the formula in that case.

Write $L=L(w)$ for this truncated
logarithm. We identify each degree $j$ with its symmetric $j$-linear
polarization $L_j$, dividing the coefficient of all $j$ distinct
arguments by $j!$. The argument of each $L_j$ is a list with one
component for each generator. All actor shifts act on an inserted
expression by shifting every letter in it on the right.

Call the product of the slot factors
$X(\sum c_l)R((v_l)_l)$ times the slot weight $f_a-f_b$ the
\emph{lifted coefficient} of a bracket starting in positions $a,b$,
for shifts $(v_l,c_l)$. Retain the total profile and, if present,
the ordered generator labels. These conventions agree with
\eqref{sl:beta} after passing to coinvariants. For a Lie expression multilinear in $p$ distinguished
positions this prescription is linear and unambiguous. Indeed
with indices fixed, the slot weight is obtained by summing the
associative coefficients according to the position of the first
letter. On a left-normed bracket this gives $f_a-f_b$.
Renumbering the positions acts by the corresponding permutation
on the lifted coefficient.

Explicitly, let $\pi:L_0\to L$ be induced by $P_0\to D$.
At total profile $s$ the independent test is the map
\[
 C_s\longrightarrow\Lambda U\otimes L,\qquad
 A\longmapsto (1\otimes\pi)\big(R(-sf_p)A\big).
\]
Indeed, by \eqref{la:mult}, left multiplication replaces $v_p$
by $v_p-s$ and adds $-s\wedge v_p/2$ to the offset sum.
This is exactly the change of shift in \eqref{cl:test}.
The remaining profile tensor belongs to $U\otimes P_0$,
and projection sends its lift to the lift on $D$. By
\eqref{la:rad} the kernel is
$R(sf_p)(\Lambda U\otimes L_0\theta)=K_s$.
This computation is at fixed ordered positions, before
passing to coinvariants.

\begin{lemma}\label{lem:blocktest}
Let $w$ be an identity of $\mathcal B_p$, and let $j<p$.
In $L_j(w)$ insert $j$ lists of Lie expressions on disjoint
nonempty sets of distinguished positions partitioning
$\{1,\ldots,p\}$. Each expression is multilinear on its set.
Arbitrary additional shifts of the individual letters and a
specialization of the old actors are allowed. The lifted coefficient
belongs to $M_K$ before taking coinvariants. If $j=1$,
it is zero.
\end{lemma}

\begin{proof}
By linearity, each list may be supported at a single generator
and have a single Lie monomial there. Fix all its labels and
ignore them for the test. Give each distinguished position its
own colour and an arbitrary elementary base entry of that colour.
In the associative algebra of the coloured construction before
the Lie quotient, let $B_l$ be the resulting Lie element in
block $l$. Every product with a repeated block vanishes, even
with different actor shifts. In particular all products of more
than $j$ block elements vanish. At each old generator use the
base input $\exp(\sum B_l)$, summing over the blocks assigned to
it. This is an element of the group of elementary units. Indeed
$1+B_l$ belongs to this group by homogeneous collection, and
the Baker--Campbell--Hausdorff calculation in block degrees at
most $j$ expresses the exponential as an ordered product of
$1+B'_I$ with homogeneous Lie elements $B'_I$ on unions of
blocks. For clarity, take the lowest nonzero block degree of
the logarithm, split it by block sets, and multiply by the
inverses of the corresponding factors. The new logarithm is
Lie and has larger lowest block degree. This terminates by
degree $j$.

Since $w$ is a law, its evaluation is trivial after quotienting by
the subgroup determined by the $N_I$. Before taking that quotient,
the collected factors therefore have their homogeneous parts in
the corresponding $N_I$. Successive comparison of homogeneous
components shows that their colour sets are unions of whole blocks. The logarithm is then a Lie expression
in the collected factors' homogeneous parts, and the $N_I$ form
a Lie ideal. Consequently the logarithm, taken in block degrees, belongs to the
sum of the $N_I$. Its component using all blocks is $j!$
times the evaluation of the expression in the lemma. It has
zero scalar. Since the initial indices at the $p$ positions
were arbitrary, the independent Clifford test gives zero in
the projected coefficient space. This test applies with further
specializations of all the actors, including the actors used
for additional shifts. Its kernel on lifted coefficients is
$K$, as claimed.

To clarify the quantifiers here, fix the labels, the Lie
monomials to be inserted, and their shifts in a target $S(W)$.
Compose the given actor specialization with any map from
$S(W)$ into the acting group of a test group, transporting
all the shifts by the same map. The old law holds for each
of these choices. In particular we may embed $W$ in arbitrarily
large odd dimensions and vary the initial entries independently.
This is the necessity direction of Lemma~\ref{cl:criterion}
on $W$, separately for each ordered label tuple.

For $j=1$ write the linear row at destination $i$ as
$\sum_{v,c}n_{i,v,c}(v,c)$. Equation~\eqref{sl:rows} gives
$\sum_c n_{i,v,c}=0$ in $\mathbb F_p$ for each $v$. In a common right
translation by $(v,c)$ of all $p$ positions, the profiles
do not depend on $c$ and the total offset involves it only
through $pc=0$. The same argument applies after an actor
specialization. Summing the linear row thus gives zero
already on lifted coefficients.
\end{proof}

For Lie series $A,B$ without constant terms, with matching lists
of variables, let $A\circ_{<p} B$ denote substitution through
degree $p-1$. The substitution also specializes the outer actors
when indicated. Write
\begin{equation}\label{eq:mix}
 \mathcal M(L,B)=
 \sum_{j=2}^{p-1}
 \sum_{\substack{d_1+\cdots+d_j=p\\ d_l\ge1}}
 L_j(B_{d_1},\ldots,B_{d_j})
\end{equation}
for the lifted coefficient in coinvariants. In each summand
the $B_{d_l}$ are polarized on successive disjoint sets of
$d_l$ positions. The terms are expanded retaining their
destination labels. Lemma~\ref{lem:blocktest} puts each
summand in $M_K$ or $K$, so \eqref{eq:mix} is interpreted
in $(M_K)_G$ or $K_G$, respectively. The order used to
number the positions within a summand makes no difference
in those coinvariants.

For a word substitution $\psi$ by words $G_i$ on the target
generators, write $S=(L(G_i))_i$, with actors supplied by the
images of the old actors. Write $I$ on the target for the
list of logarithms through degree $p-1$ of
\[
                     \exp(Z^{x'_l})\exp(-Z)
\]
with a single unlabelled letter $Z$. Inserting $I_1$ gives
the Fox boundary $E$ in every position. Write $I^{\rm src}$
for the corresponding list with the source generators.
On unlabelled coefficients write $a_*=\psi_*$ for the actor map.
For $a=(g,\mu)$ it sends profile $s$ to $gs$ and acts on the
exterior factor by $X(\mu(s))\Lambda g$. There are formal
identities through degree $p-1$,
\[
 L(\psi w)=L(w)\circ_{<p} S,\qquad
 S\circ_{<p} I=a_* I^{\rm src}.
\]
The first follows by moving actors to the left in successive
substitutions. For the second, the target inputs
$x'_l\exp(Z^{x'_l})\exp(-Z)=\exp(Z)x'_l\exp(-Z)$
are simultaneously conjugated actors. On formal series $a_*$
here means substitution of actors in the shifts.

\begin{lemma}\label{lem:blockcomp}
Set $e(w)=\mathcal M(L(w),I^{\rm src})$ and $Y=\mathcal M(L(w),S)$.
In $K_G$ on the target we have
\[
                         a_* e(w)=e(\psi w)+E Y .
\]
\end{lemma}

\begin{proof}
Let $W$ be the target profile space. By \eqref{la:inclusion} it suffices to compare the $q_s$
coordinates for every target profile $s$. We describe this
comparison on numbered positions. For $T\in K$ before taking
coinvariants and any position $l$, we have
\[
 q_s(T_s)=2\operatorname{sc}\big(f_l R(-sf_p)T_s\big)
                  \pmod{s\Lambda W}.
\]
Indeed $R(-sf_p)T_s=Z\theta$ and \eqref{la:rad} applies.
Modulo $s\Lambda W$ the normalizing factor is one. A permutation
of the positions merely changes $l$ in this scalar calculation,
and the answer is independent of $l$. At $s=0$ the formula is
an equality in $\Lambda W$. The scalar can also be read
directly on the atoms of a numbered contribution. For a shift
list $(v_j,c_j)$ and first two bracket positions $a,b$, its
contribution modulo $s\Lambda W$ is
\[
 X\!\left(\sum_j c_j\right)
 \left(\delta_{la}-\delta_{lb}
         +\tfrac12 v_l\wedge(v_a-v_b)\right).
\]
To see this, expand $R(\sum_j v_j f_j)=\prod_j(1+v_jf_j)$
in the orthogonal basis of the full slot space, where $f_j^2=1/2$.
In $2\operatorname{sc}(f_l R f_a)$ only the empty subset for
$l=a$ and the subset $\{l,a\}$ for $l\ne a$ contribute.
Reversing the order of $l,a$ changes both the Clifford and the
exterior signs, giving $v_l\wedge v_a/2$ in either order.
Subtract the expression with $a$ replaced by $b$. The sum over
a full contribution $T_s\in K_s$ is independent of $l$.

Expand $a_*e(w)=\mathcal M(L,S\circ_{<p} I)$. Fix an outer
degree $2\le j<p$. In its $b$th argument take $S_{h_b}$ with
inputs $I_{d_{b,1}},\ldots,I_{d_{b,h_b}}$, where all indices are
positive and $\sum_{b,t}d_{b,t}=p$. Number the final positions
consecutively. Keep the entire outer $L_j$ with these inputs
as one contribution $T$. By Lemma~\ref{lem:blocktest}, $T\in K$.
Within the $b$th argument there are $m_b=\sum_t d_{b,t}<p$
positions. Polarizing that argument averages over $m_b!$
numberings. By the scalar calculation above each gives the same
$q_s(T_s)$. Thus the consecutive numbering suffices on this side.

Now put $h=\sum_b h_b$. If $h=p$, every $d_{b,t}=1$.
Inserting $I_1$ in every position gives exactly the coordinate
of $EY$. In a slot with label $i$ the linear block is
$Z^{x'_i}-Z$, so a shift $\xi$ gives the difference of
shifts $x'_i\xi$ and $\xi$. If $h<p$, compare with the degree-$h$ part of
$L\circ_{<p} S$ in $e(\psi w)$. Its polarization averages
over permutations of the $h$ inputs. For each such permutation
reindex the sum over the ordered positive size lists
$(d_1,\ldots,d_h)$ of sum $p$ by the same permutation.
This is a bijection, including for lists with equal sizes.
Match the $i$th final position in each block to the $i$th
position of the moved block. The two contributions then
differ only by a renumbering of $T$, so they give the same
coordinate. Averaging over $h!$ therefore leaves the sum
unchanged. The additional terms rooted at $L_1$ are zero by
Lemma~\ref{lem:blocktest}. This proves equality in every
coordinate. No averaging over $p!$ positions is involved.
\end{proof}

\begin{lemma}\label{lem:blockadd}
For identities $w,w'$ of $\mathcal B_p$ one has
$e(ww')=e(w)+e(w')$ in $K_G$.
\end{lemma}

\begin{proof}
Both words have trivial actor. Thus $L(ww')$ is the
Baker--Campbell--Hausdorff series on $L(w),L(w')$ through degree
$p-1$. Every nonlinear term is a Lie bracket expression on at
least two such factors. Polarize, insert the blocks from $I$
and keep total degree $p$. For each fixed distribution of
positions to factors, if any factor has degree one in the
final letters, its coefficients at each shift profile sum
to zero with central multipliers $X(c)$, by the singleton
test $\sum_c n_{i,v,c}X(c)=0$. Inserting a shifted letter
in that factor introduces a shear depending on $v$ and the
inserted profile only. Thus this factor kills the lifted
coefficient. Otherwise, at the outermost bracket both
arguments have degree at least two. For fixed letters and
indices with their positions distinguished, the sum of
associative coefficients of a Lie bracket is zero.
Consequently each first-letter coefficient of the outermost
bracket vanishes, since the factor not supplying the first
letter has coefficient sum zero. So every nonlinear term
has zero lifted coefficient before taking coinvariants.
\end{proof}

\subsection{The permutation sum on coloured inputs}

\begin{lemma}\label{lem:topcolour}
For every identity $w$ of $\mathcal B_p$ one has $N y(w)\in M_K(U)$.
\end{lemma}

\begin{proof}
Take pure actors in any coloured group of the odd family.
Give each of the $p$ positions an arbitrary generator label and
an arbitrary elementary entry of its own colour. For each
label $i$ let $B_i$ be the sum of the entries bearing it.
In the associative algebra before taking the Lie quotient,
put $D_i=\operatorname{ex}(B_i)$. Choose $D_i^*$ in
the group of elementary units agreeing with $D_i$ below
degree $p$. Such an element exists by homogeneous collection
of the exponential through degree $p-1$, as in
Lemma~\ref{lem:blocktest}. The difference has only degree $p$.

In the suffix evaluation of $w$, replacing $D_i^*$ by $D_i$
changes only the top component, by the signed sum of the
translated differences. The raw functional $\Phi$ on
associative tensors of length $p$ reads the first profile
times the exterior unit of the total offset, in top exterior
degree at total profile zero. After translating all letters
of a tensor on the right by $(v,c)$, this functional depends
on $v$ and not on $c$, since $pc=0$. Hence the signed sum
has zero image under $\Phi$, by the singleton test at each
old shift profile. The same reasoning applies after any
specialization of actors.

Apply $\operatorname{lo}$ to the suffix product, using first the
genuine inputs $D_i^*$. Since $w$ is a law, this product is collected
from factors $1+z_J$, $z_J\in N_J$, on nonempty colour sets
$J$. The $z_J$ on proper sets erase to zero in the algebra
recording total profile, total offset and the first profile,
by the computation of the order of $O_{p,n}$. Indeed at total
profile $s$ record the sum of $X(\sum c_l)$ and the sum
of the same terms weighted by the first profile, with the
associative coefficients included. For a Lie element of length
at least two the first sum is zero automatically. Bracketing
with elementary entries of the remaining colours detects the
second sum by selecting the profile and supplying any extra
offset. For a singleton the first sum is zero by the singleton
test, and the second is $s$ times the first. For disjoint sets the
two entries multiply by $(A,H)(B,J)=(AB,HB)$, with
convolution in the total profile. Thus a product involving
such a factor again has zero image. Products on overlapping
sets are zero already.
The top factor has zero image under $\Phi$. These statements
also apply to $\operatorname{lo}$, a polynomial in the suffix product minus one with
zero constant term. Returning to $D_i$ changes only its
linear term, by the top difference just treated.

In degree $p$, expand this logarithm and test the component
using all colours. Each assignment of the selected entries
to the letters of a term contributes once. A central shift
$(0,c)$ multiplies the test by $X(c)$ in the exterior factor,
since it adds $c$ to the total offset independently of the
starting indices. Thus in $\operatorname{lo}(D_w)$ one may first collapse the letters
$\tau_{i,(v,c)}=X(c)t_{i,v}$, specializing the exterior
coefficients and the shifts afterwards. By Lemma~\ref{sl:primitive}, the length-$p$ polynomial is
a sum of a Lie part and pure powers. For the Lie part of
the collapsed degree-$p$ term the sum of assignments gives
the indicated ordered label component of $N y(w)$. For a
pure $p$th power of a collapsed letter every permutation
occurs with the same indices and offset sum. Summing the
first profiles gives $(p-1)!$ times the total profile, which
is zero on the support of $\Phi$. The same holds with any
even exterior coefficient on that power.

Thus the Lie contribution vanishes on all choices of the
initial indices, for every specialization of actors.
The independent Clifford criterion puts its lifted coefficient
in $K$. Here one can apply the criterion also with even
exterior coefficients, since these are linear combinations
of $X(c)$ and hence can be represented by extra central shifts.
The ordered labels were arbitrary.
\end{proof}

\subsection{Composition in the highest tensor degree}

In the degree-$p$ part of a substituted word, a term originally of
length $p$ uses only the linear parts of the substitution. A shorter
term contributes only if at least one of its entries is replaced by
a nonlinear term. These give the first and second terms on the
right of \eqref{sl:sub}, respectively. Both are computed in the
ambient coinvariants. The map from the radical coinvariants to the
ambient coinvariants can have a kernel, so the space in which each
equality holds is specified below.

\begin{proposition}\label{sl:composition}
With $S,I^{\rm src}$ as above, the following equalities hold
in the ambient coinvariants $M(W)_G$ and $C(U)_G$, respectively,
\begin{align}
 y(\psi w)&=\psi_* y(w)+\mathcal M(L(w),S),\label{sl:sub}\\
 0&=E y(w)+\mathcal M(L(w),I^{\rm src}).\label{sl:inner}
\end{align}
Also $y(ww')=y(w)+y(w')$ for two laws in the same rank.
\end{proposition}
\begin{proof}
In the target algebra on the letters $t_{l,a}$ take as inputs
the actors of the words $G_i$ with base units $B_i$ given by
their suffix products on the elementary exponentials. For the
second equality instead keep the source actors and use just
one label, taking
$B_i=\operatorname{ex}(t_0^{x_i})\operatorname{ex}(-t_0)$.
In both cases let $A_i$ be the linear part of $B_i-1$, and
let $V_i$ be the logarithm of $B_i$ through length $p-1$.
Its components are obtained from $S$ or $I^{\rm src}$,
respectively, by replacing shifted letters by the corresponding
$\tau$'s.

In the suffix product of $w$ we can replace $B_i$ by
$\operatorname{ex}(V_i)$ without changing the product through
length $p$. The discrepancy is in length $p$ and contributes
additively with each suffix shift and sign. On that length the
action of a central shift $(0,c)$ is multiplication by
$X(c)^p=1$. Hence the discrepancies cancel by
$n_{i,a}=0\bmod p$, also after specialization of the actors.

Take $\operatorname{lo}$ of the product so obtained. In length
$p$ sort its terms by the number of factors from the $V_i$
they use, counting each occurrence separately. For fewer than
$p$ factors we get exactly the ordinary truncated suffix logarithm
$L(w)$ on the inserted $V_i$. Its linear term has no contribution
in this length. The terms with $2\le j<p$ factors are Lie
polynomials, and their image by $\beta$ is the image of
\eqref{eq:mix} in the ambient coinvariants. Indeed collapsing
shifted letters to the $\tau$'s multiplies by the product of
their exterior units, as in \eqref{sl:beta}. In these
coinvariants one can forget the numbering of positions, so
the polarization averages inside each block recover the
ordinary unpolarized computation.

For exactly $p$ factors only the linear inputs $A_i$ occur.
The resulting polynomial is obtained from the degree-$p$
polynomial of Lemma~\ref{sl:primitive} by the algebra map
\[
 b\longmapsto(\Lambda g)b\quad (b\in\mathcal E_U),\qquad
 t_{i,a}\longmapsto A_i^{\psi(a,0)} .
\]
For the second equality take the identity actor map here.
Indeed this sends $\tau_{i,h}$ to $A_i^{\psi h}$, since central
shifts act on linear inputs by the exterior unit. It sends
the Lie part to a Lie polynomial with $\beta$-image
$\psi_* y(w)$ in the first case or $Ey(w)$ in the second.
In the first case the coefficients of the row $A_i$ are the
right Fox derivatives of $G_i$ by the suffix rule. A derivative
index $h'$ followed by an old shift $h$ gives $h'\psi(h)$,
which is the order in \eqref{la:sub}. In the second case the
row is $t_0^{x_i}-t_0$.

Finally each pure power contributes pure powers of target
letters together with $J(A_i^{\psi(a,0)})$, with multiplier
$n_{i,a}/p$. For fixed $i$, Lemma~\ref{sl:jacobson} makes the
$\beta$-image independent of $a$. Its total multiplier is
\[
  \sum_a \frac{n_{i,a}}p=\frac{1}{p}\sum_a n_{i,a}
                  \equiv 0\pmod p
\]
by \eqref{sl:rows}. The individual multipliers need not vanish. Separation of the
pure powers from the Lie part is unique. In the substitution
case the actual product is $D_{\psi w}$. In the second case
the inputs are simultaneous conjugates of the pure actors
by the same unit, so the actual product is one. Taking the
Lie part and applying $\beta$ proves both equalities.

For additivity, $D_{ww'}=D_wD_{w'}$ since the two free actors
are trivial. Both logarithms start in length at least two. Hence
the Baker--Campbell--Hausdorff calculation through length $p$
uses fewer than $p$ factors and only denominators prime to $p$.
In every nonlinear term only Lie components below length $p$
occur, and its outermost bracket has both arguments of length
at least two. Its $\beta$-image is zero. This proves additivity.
\end{proof}

\subsection{An invariant of ordinary identities}

The two substitution formulas have a common error term $Y$.
It enters the top coefficient as $+Y$ and the correction as
$-EY$. Lemma~\ref{la:zero} shows that their contributions to
$\lambda_0$ cancel.

\begin{theorem}\label{main:omega}
On $\operatorname{Id}_r(\mathcal B_p)$ the formula
\[
                     \Omega(w)=\lambda_0(y(w),e(w))
\]
defines a homomorphism to the additive group of
$\Lambda^{\rm even} \mathbb F_p^r$. Its values are invariant under
conjugation. For any ordinary substitution $\psi$ of words
in $t$ variables for the original $r$ variables,
\[
                \Omega(\psi w)=(\Lambda g)\Omega(w),
\]
where $g\colon \mathbb F_p^r\to \mathbb F_p^t$ is the linear part of $\psi$
modulo $p$.
\end{theorem}
\begin{proof}
Every bracket atom is odd: $R$ has even total parity,
the offsets are even and the slot weight is odd.
Lemma~\ref{lem:topcolour} gives $Ny(w)\in M_K(U)$.
By Lemma~\ref{lem:blocktest}, $e(w)$ is defined in $K(U)_G$.
Equation~\eqref{sl:inner} implies that the scalar part of
$Ey(w)+e(w)$ vanishes profile by profile, since the scalar
map factors through the ambient coinvariants. These are
precisely the conditions in \eqref{la:H}. The
logarithms used to form the two entries depend only on the
free group word, since adjacent inverse factors cancel
through the lengths under consideration. Additivity follows
from Proposition~\ref{sl:composition}, Lemma~\ref{lem:blockadd}
and linearity of \eqref{la:lambda}.

For the substitution let $Y=\mathcal M(L(w),S)$, as in
Lemma~\ref{lem:blockcomp}. In the two spaces of coinvariants
in \eqref{la:H}, the new pair is
\[
         (\psi_* y(w)+Y,\ \psi_* e(w)-EY).
\]
Here the first component uses the image of $Y$ in the
ambient coinvariants by \eqref{sl:sub}. The second uses
$Y$ in $(M_K)_G$ itself, by Lemma~\ref{lem:blockcomp}.
Thus Lemma~\ref{la:zero} removes both corrections together,
and Theorem~\ref{la:nat} gives the result. Simultaneously
conjugating every variable by a fixed word gives a
substitution with identity linear part, which proves
invariance under conjugation.
\end{proof}

For a law $w$ on $r$ variables, denote by $\Omega_n(w)$ the
degree-$n$ component of $\Omega(w)$ in $\Lambda^n\mathbb F_p^r$.

\begin{lemma}\label{read:deduction}
For $n\ge1$ the kernels of $\Omega_n$ in all free ranks
are closed under products, inverses, conjugation and
arbitrary word substitutions. They contain every law
of $\mathcal B_p$ in fewer than $n$ variables.
Consequently any law with nonzero $\Omega_n$ is not
a consequence of all such laws.
\end{lemma}
\begin{proof}
Additivity and conjugation invariance give the first
three closure properties. The substitution formula
gives the fourth, since $\Lambda g$ preserves degree.
For $r<n$ the space $\Lambda^n \mathbb F_p^r$ is zero.
By Section~\ref{intro:section}, a consequence in rank $t$
is a finite product of conjugates of substituted laws and their
inverses in the countably generated free group. Retract to the
first $t$ generators by sending all extra generators to one.
The consequence is fixed, and each substitution is now a
substitution into rank $t$. Each factor therefore belongs to
the kernel in rank $t$, and so does the product.
\end{proof}

\section{A family of identities from disjoint pairs}\label{sec:pairwords}

For each $m\ge2p$ we construct a law $W_m=1$ on $2m$ variables
with $\Omega(W_m)=e_1\cdots e_{2m}$. By
Lemma~\ref{read:deduction}, such a law cannot follow from laws in
fewer than $2m$ variables. We arrange the variables in pairs.
The first $2p$ pairs determine the factors of $W_m$. Each remaining
pair contributes a further commutator in the first entry of each
factor.

\subsection{A multilinear polynomial}

Take commuting indeterminates $T_i,A_i,B_i$ for $i\in J=\{1,\ldots,2p\}$
over $\mathbb F_p$. Put
\[
 D_{ab}=A_aT_b-A_bT_a,\qquad D'_{ab}=B_aT_b-B_bT_a,
 \qquad H_{ab,cd}=D'_{ab}D_{cd}-D_{ab}D'_{cd}.
\]
For a list $L=((a_1,b_1),\ldots,(a_p,b_p))$ using each index of
$J$ once, set
\[
 H_L=H_{a_1b_1,a_2b_2}\prod_{j=3}^p D_{a_j b_j}.
\]
In the group word, $T_i$ will contribute the central difference
from pair $i$, and $A_i$ its linear row. Replacing $A_i$ by
$B_i$ marks that row as the first letter in an associative
expansion. We want every position in a set of $p$ indices to occur
with the same coefficient. In the group calculation this sum
over the possible marks will give the vector $\theta$.
More precisely, we seek $c_L\in \mathbb F_p$ such that
\begin{equation}\label{pair:pol}
 \sum_L c_L H_L=
 \sum_{\substack{I\subseteq J\setminus\{2p\}\\|I|=p}}
 \left(\sum_{i\in I} B_i\prod_{j\in I\setminus\{i\}}A_j\right)
 \prod_{j\in J\setminus I}T_j.
\end{equation}

\begin{lemma}\label{pair:exist}
Equation~\eqref{pair:pol} has a solution for every odd prime $p$.
\end{lemma}

\begin{proof}
Write each monomial of the indicated type as a string of letters
$T<A<B$ in index order, with multiplicities $(p,p-1,1)$.
For adjacent letters $u<v$ and any $l>0$ define a linear map by
summing over the ways to change $l$ letters $v$ into $u$.
The right side of~\eqref{pair:pol} is killed by all these maps.
Changing $B$ to $A$ gives each resulting monomial $p$ times.
Changing $l$ letters $A$ to $T$, for $1\le l\le p-1$, gives
each resulting monomial $\binom{p-1+l}{l}$ times, since index
$2p$ is excluded from the choices. This number is zero in $\mathbb F_p$.

Consider a nonzero element of the common kernel and its
lexicographically least string with nonzero coefficient. We claim that
in each prefix the numbers of occurrences of $T,A,B$, in that order,
are weakly decreasing. Otherwise let $U,V$ be the
sets of positions of adjacent letters $u<v$ in a violating prefix,
with $|U|<|V|$. Keep fixed the positions of the third letter.
For every $F\subseteq U$ sum the coefficients of strings retaining
$v$ at all its original suffix positions and having $v$ also at
all positions of $F$. The sum is zero, by the map changing
$|V|-|F|$ letters $v$ to $u$. Indeed it is the coefficient of
the string having $v$ precisely at the specified positions.
Inclusion-exclusion gives zero for the sum retaining those suffix
positions and forbidding $v$ at $U$. Every string in this last
sum other than the original is lexicographically smaller, since it
must change some prefix $v$ to $u$. This is a contradiction.

List the indices of the smallest string in three increasing rows
according to their letters, aligning the rows on the left. The
prefix condition makes each column increasing. Form the signed
sum over permutations within the columns. It has the same
smallest string with coefficient one and is in the common kernel.
Indeed under $v\mapsto v+z u$ each column determinant containing
$v$ already contains $u$ and is unchanged. The coefficients of
$z^l$ are the maps above. Subtract the corresponding multiple of
this signed sum and repeat. The procedure terminates because the
smallest string strictly increases.

Each signed sum is, up to sign, a product of $p-2$ factors $D$,
one determinant on three indices, and one factor $T$. On the last
four indices use the identity
\[
 T_d\det\begin{pmatrix}
 B_a&B_b&B_c\\ A_a&A_b&A_c\\ T_a&T_b&T_c
 \end{pmatrix}
   =\tfrac12(-H_{ab,cd}+H_{ac,bd}+H_{ad,bc}).
\]
This follows by expansion and gives the required coefficients.
\end{proof}

\subsection{The group words}

Write $h_i=[x_{2i-1},x_{2i}]$ and $t_i=e_{2i-1}\wedge e_{2i}$
for $1\le i\le m$. Put
\[
 C_{ab}=[h_a,h_b],\qquad C^*_{ab}=[C_{ab},h_{2p+1},\ldots,h_m],
\]
omitting the extra commutators when $m=2p$. Use any solution of
\eqref{pair:pol}, with exponents lifted to $0,\ldots,p-1$, and
form the product in lexicographic order of the lists $L$,
\begin{equation}\label{pair:word}
 W_m=\prod_L
 [C^*_{a_1 b_1}, C_{a_2 b_2},\ldots,C_{a_p b_p}]^{c_L}.
\end{equation}
Write $r_i$ for the right Fox row of $h_i$ in the free actor group
and $\theta=\sum_{j=1}^p f_j$ for the constant slot vector.
For a $p$-subset $I$ let $r_I$ mean the tuple of rows $r_i$,
$i\in I$, in increasing order, expanded multilinearly in their
generator labels and actor shifts.

\begin{proposition}\label{pair:coefficient}
The word $W_m$ is a law of both $\mathcal A_p$ and $\mathcal B_p$.
In the expansion of its
length-$p$ brackets with slot weight $f_1-f_2$, simultaneous
reordering of the slots and their weights gives the representative
\begin{equation}\label{pair:rep}
 \sum_{\substack{I\subseteq J\setminus\{2p\}\\|I|=p}}
         r_I\,\theta\prod_{1\le j\le m,\ j\notin I}t_j.
\end{equation}
Here a central shift $(0,c)$ acts by multiplication by $X(c)$.
All generator labels in a term are distinct. Applying the Fox
boundary in each slot of this representative leaves only total
profile zero, with all slot profiles zero and coefficient
$(t_1\cdots t_m)\theta$.
\end{proposition}

\begin{proof}
The actors $\bar h_i=(0,t_i)$ commute. Thus $C_{ab}$ has trivial
actor and, by the suffix rule, its first row is
$r_a(\bar h_b-1)-r_b(\bar h_a-1)$. Further commutation with $h_i$
multiplies this row by $\bar h_i-1$. In every slot the multiplier
becomes $X(t_i)-1=t_i$. Only first rows contribute to the
length-$p$ brackets.

In expanding a bracket, mark the row in its first slot positively
and the row in its second slot negatively. A mark on a row in
position $j$ after reordering represents the basis vector $f_j$.
In the polynomial notation $A_i$ stands for the unmarked row,
$B_i$ for the same row marked, and $T_i$ for $t_i$. Thus the bracket
is represented by $H_L$ times $\prod_{j>2p} t_j$. Reordering is
unambiguous because the chosen row indices are distinct. Summing with the coefficients $c_L$ and applying \eqref{pair:pol}
gives \eqref{pair:rep}. Since $r_i$ uses only the labels $2i-1,2i$,
distinct rows contribute distinct generator labels to each term.

In a coloured evaluation for $\mathcal B_p$, fix one elementary term per chosen row.
Repeated colours contribute zero. For distinct colours the top
bracket functional pairs the slot weight with the list of evaluated
profiles and multiplies by the exterior unit of the sum of offsets,
on the support where the sum of profiles is zero. For $\theta$
this pairing is exactly the sum of profiles. Hence the value is
zero under all substitutions. For $\mathcal A_p$ the pairing is
with the list of colour weights $(\lambda_{i_1},\ldots,\lambda_{i_p})$.
Distinct colours use every weight once, so the pairing with
$\theta$ is again zero by $\sum_i\lambda_i=0$.

The application of $E$ to the ordered representative can be
made one slot at a time. In the slot for row $r_i$, summing
over its generator labels $l$ replaces its shifts by
\[
 \sum_l(x_l-1)w_l(h_i)=\bar h_i-1
\]
in the actor group ring, by \eqref{la:fox}. The order of
multiplication here follows from the left action $U_j$.
Both shifts in this difference have zero profile, and their
exterior multipliers differ by $t_i$. The other slots are
unchanged because their actions commute with $U_j$. Thus each summand in \eqref{pair:rep} contributes
$(t_1\cdots t_m)\theta$. There are $\binom{2p-1}{p}$ summands, one
for each $p$-subset of $J\setminus\{2p\}$. Comparing coefficients of
$z^p$ in $(1+z)^{2p-1}=(1+z^p)(1+z)^{p-1}$ over $\mathbb F_p$
gives $\binom{2p-1}{p}\equiv1\pmod p$, as required.
\end{proof}

\begin{theorem}\label{pair:value}
For $m\ge 2p$ the invariant of the word \eqref{pair:word}
is
\[
                  \Omega(W_m)=e_1 e_2\cdots e_{2m}.
\]
In particular $W_m=1$ does not follow from all the
identities of $\mathcal B_p$ in fewer than $2m$ variables.
\end{theorem}
\begin{proof}
Before any central coordinates are identified, each $C_{ab}$
and $C_{ab}^*$ has trivial actor. Its base expansion is one
plus terms of positive length. Every bracket in
\eqref{pair:word} therefore starts, after the constant
one, in length at least $p$. Hence the logarithm through
length $p-1$ is zero and $e(W_m)=0$. The term of length
$p$ is the sum of the brackets of the linear rows with
the indicated exponents. It is already a Lie polynomial.
It follows from \eqref{sl:beta} that
\eqref{pair:rep} represents $y(W_m)$, each tuple of
shifts $(v_j,d_j)$ being represented by
$X(\sum d_j)R(\sum v_j f_j)$ at its total profile.
To see that it belongs to $M_K(U)$, multiply an atom at
$s=\sum v_j$ on the left by $R(-sf_p)$. The lift now has
profile sum zero and belongs to $\Lambda U\otimes L_0$.
Its rightmost factor is still $\theta$. Thus the original
atom lies in $K_s$, even when $s\ne0$.
Let $z$ denote this ordered representative. We compute the class of
$Ez$ in $K(U)_G$. To see why its image in $C(U)_G$ does not
determine it, consider the boundary of the row of $C_{ab}$ before
the slots are reordered.
\[
 (\bar h_a-1)(\bar h_b-1)-(\bar h_b-1)(\bar h_a-1)=0.
\]
Thus the boundary vanishes in the original bracket order.
Reordering preserves its ambient class, so $Ez$ has zero image
in $C(U)_G$. At profile zero the natural map from $K(U)_G$ to
$C(U)_G$ is zero by \eqref{la:inclusion}. We must therefore
evaluate $Ez$ on the ordered representative itself to apply
Lemma~\ref{la:zero}. Proposition~\ref{pair:coefficient} gives
\[
 \Omega(W_m)=q_0\big((t_1\cdots t_m)\theta\big)=t_1\cdots t_m .
\]
Take $n=2m$. The invariant just computed is nonzero in
degree $n$, so Lemma~\ref{read:deduction} gives the
asserted failure of deduction.
\end{proof}

\section*{Acknowledgment}
The authors acknowledge the use of AI tools for exploratory discussions and language refinement during the preparation of this work.

\end{document}